\documentclass{article}
\usepackage[english]{babel}
\usepackage{graphicx}
\usepackage{amsmath}
\usepackage{amssymb}
\usepackage{amsthm}
\usepackage{xcolor}
\usepackage{mathrsfs}
\usepackage{amsfonts}
\usepackage{mathtools}
\usepackage{stmaryrd}
\usepackage{hyperref}
\usepackage{enumerate}

\numberwithin{equation}{section}

\newtheorem{thm}{Theorem}[section]
\newtheorem{prop}[thm]{Proposition}
\newtheorem{lem}[thm]{Lemma}
\newtheorem{rmk}[thm]{Remark}
\newtheorem{defi}[thm]{Definition}

\newtheorem{ass}{Assumption}[section]

\def\d{\text{\rm{d}}}
\def\dt{\mathrm{d} t}
\def\dx{\mathrm{d} x}
\def\dy{\mathrm{d} y}
\def\dz{\mathrm{d} z}
\def\dr{\mathrm{d} r}
\def\ds{\mathrm{d} s}

\def\E{\mathbb{E}}
\def\P{\mathbb{P}}
\newcommand{\Ttwo}{\mathbb{T}^2}

\allowdisplaybreaks

\title{The stochastic Euler equations driven by jump noise}
\author{%
  Chongyang Ren$^{a}$, Jianliang Zhai$^{a}$ and Jiahui Zhu$^{b}$\\
  {\small $a$. School of Mathematical Sciences,
  University of Science and Technology of China, Hefei, China}\\
  {\small $b$. School of Mathematical Sciences,
  Zhejiang University of Technology, Hangzhou, China}%
}
\date{}

\begin{document}

\maketitle
\begin{abstract}
We prove strong existence and pathwise uniqueness for the two-dimensional Euler equation on $\mathbb T^2$ in the class of solutions with bounded vorticity.
The equation is driven by pure-jump L\'evy transport noise in the Marcus sense. Following a Lagrangian approach, we first construct a unique measure-preserving stochastic flow solving the associated nonlinear characteristic equation. We then show that transporting the initial vorticity along this flow yields a weak solution and that every bounded weak solution admits this representation.
\end{abstract}

\section{Introduction}

We study the stochastic two-dimensional Euler equation on the torus $\mathbb T^2=(\mathbb R/\mathbb Z)^2$, written in vorticity form as
\begin{align}\label{Eq-Euler}
\mathrm{d}\xi + u^\xi\cdot\nabla\xi\,\mathrm{d}t + \sum_{i=1}^d \sigma_i\cdot\nabla\xi \diamond \mathrm{d}L^i_t = 0,\qquad
\xi\big|_{t=0} = \xi_0.
\end{align}
Here $\xi_0$ is its initial value, and the velocity is recovered through the Biot--Savart law
\[
u_t^\xi(x) = K*\xi_t(x) = \int_{\mathbb{T}^2} K(x-y)\xi_t(y)\,\mathrm{d}y.
\]
The kernel is $K = \nabla^\perp G = \left(-\partial_2 G,\partial_1 G\right)$, where $G$ is the Green function of the Laplacian on $\mathbb T^2$, normalized to have zero mean. Equivalently,
\[
u^{\xi} = -\nabla^\perp(-\Delta)^{-1} \xi.
\]
The fields $\sigma_1,\ldots,\sigma_d$ are divergence-free and belong to $C^{1,1}$, while $L=(L^1,\ldots,L^d)$ is an $\mathbb R^d$-valued pure-jump L\'evy process of the form \eqref{Eq-Levy} below. The symbol $\diamond$ denotes the Marcus integral. 

For the deterministic two-dimensional Euler equation, Yudovich
\cite{Yudovich1963} established global existence and uniqueness
in the class of bounded vorticities; see also
\cite{MarchioroPulvirenti1994,MajdaBertozzi2002} for the
classical theory and its Lagrangian formulation.
Yudovich \cite{Yudovich1995} further proved uniqueness for
certain classes of unbounded vorticities under suitable
restrictions on the growth of their $L^p$ norms.
More recently, Crippa and Stefani \cite{CrippaStefani2024}
established existence in localized Yudovich spaces and
uniqueness under suitable growth assumptions through
a Lagrangian approach.

The stochastic Euler equation has been studied for several types of noise. Bessaih and Flandoli \cite{BessaihFlandoli1999} and Kim \cite{Kim2002} obtained existence and uniqueness results for spatially regular additive perturbations, while Brze\'zniak and Peszat \cite{BrzezniakPeszat2001} constructed martingale solutions for multiplicative noise by a vanishing-viscosity argument. For Stratonovich Brownian transport noise, Brze\'zniak, Flandoli and Maurelli \cite{BFM-16} established strong existence and pathwise uniqueness on $\mathbb T^2$ with bounded initial vorticity. Their proof constructs a measure-preserving stochastic flow and shows that every bounded weak solution is obtained by transporting the initial vorticity along this flow. The transport structure supplies a uniform bound on the vorticity throughout the argument.

The bounded-vorticity theory also extends to transport perturbations driven by continuous geometric rough paths of finite $p$-variation, $2\leq p<3$. Roveri and Triggiano \cite{RoveriTriggiano2026} proved existence and uniqueness for bounded vorticity on $\mathbb T^2$, together with a flow representation and continuity of the solution map. Galeati, Leahy and Nilssen \cite{GaleatiLeahyNilssen2026} developed a theory of nonlinear rough continuity equations that includes the two-dimensional Euler equation on $\mathbb R^2$ with vorticity in $L^1\cap L^\infty$. Their results combine flows for Osgood drifts with the analysis of weak transport equations to obtain existence, uniqueness and stability.

For a discontinuous driver, the stochastic integral must also specify how the vorticity is transported across a jump. The Marcus interpretation is natural for this purpose. A jump of size $z$ moves a particle by the time-one map $\varphi_z$ generated by $\sum_{i=1}^d z_i\sigma_i$, and transports the vorticity by composition with $\varphi_z^{-1}$. The usual chain rule for smooth observables is preserved, and the divergence-free condition gives $\det D\varphi_z=1$, so this transport preserves the $L^\infty$ norm. These properties allow the characteristic description of the deterministic equation to persist through jumps. We refer to \cite{KPP95,Kunita2019} for canonical stochastic equations and their flows, to \cite{HartmannPavlyukevich2023} for linear Marcus transport equations, and to \cite{ChevyrevFriz2019} for the rough path formulation of canonical equations.

For linear transport equations, Brze\'zniak, Priola, Zhai and Zhu \cite{BPZZ25} established existence and pathwise uniqueness of bounded weak solutions for a class of bounded
H\"older drifts and non-degenerate L\'evy noises of stable type. Their results demonstrate regularization by noise, with solutions represented through the associated stochastic
flow of diffeomorphisms. Luo and Teng \cite{LuoTeng2025} studied eddy-viscosity limits for the two-dimensional Euler equation driven by Marcus transport noise. Here we prove existence and pathwise uniqueness of bounded weak solutions to the two-dimensional Euler equation with divergence-free $C^{1,1}$ noise fields and a general L\'evy measure. No non-degeneracy condition on the noise or moment assumption on the large jumps is required. The solution is
represented by a measure-preserving stochastic flow with c\`adl\`ag trajectories and spatial H\"older regularity.
Following \cite{BFM-16}, we first construct the characteristic flow for
a prescribed log-Lipschitz velocity. For the Euler equation, the velocity
is itself determined by the flow through the Biot--Savart law. To compare
the velocities generated by two measure-preserving flows, we use the
$L^1$ estimate for translations of the Biot--Savart kernel. This gives
an Osgood estimate for the distance between the flows, which we use
both to prove convergence of the iteration and to obtain uniqueness.

For a general L\'evy measure, the main difficulty in this construction
comes from the large jumps. The Lipschitz bound for a Marcus jump map
grows exponentially with the jump size, and need not be integrable
against the L\'evy measure. We therefore construct the flow first with
jumps of size at most $R$. If the cutoff is increased, uniqueness shows
that the two flows agree before the first jump of size greater than $R$.
Almost surely, only finitely many jumps larger than one occur on $[0,T]$,
so the truncated flows eventually agree on the whole interval. This
gives the flow for the original equation. Its spatial H\"older regularity
follows because the exponent in the estimate for the truncated flows
can be chosen independently of $R$.

Pushing forward the initial vorticity by the nonlinear flow gives a weak
solution. To prove the converse, we start with an arbitrary bounded weak
solution and follow its spatial mollification along the characteristic
flow of its own velocity. At a jump, the vorticity and the point at which
it is evaluated change simultaneously. Their combined increment gives
a commutator of order $|z|$ in $L^2$. In the small-jump compensator,
the first-order transport term cancels, leaving a remainder of order
$|z|^2$ in $L^1$. These bounds are uniform in the mollification parameter
and allow us to pass to the limit using only
$\int_{|z|\le1}|z|^2\,\nu(\mathrm dz)<\infty$ for the small jumps.
We thus recover the transport representation for every bounded weak
solution. Its characteristic flow then solves the nonlinear flow
equation, whose uniqueness determines the vorticity.
We now give the precise formulation and state the main results.

We denote by $L^\infty(\mathbb T^2)$ the space of real-valued essentially bounded functions, with norm
\[
\|f\|_{L^\infty(\mathbb{T}^2)} = \operatorname{ess\,sup}_{x\in\mathbb{T}^2}|f(x)|.
\]
The space $C^{1,1}(\mathbb{T}^2;\mathbb{R}^2)$ consists of continuously differentiable vector fields with Lipschitz derivative. We use the norm
\[
\|F\|_{C^{1,1}} = \|F\|_{L^\infty} + \|DF\|_{L^\infty} + \operatorname{Lip}(DF),
\]
where $DF$ is the derivative matrix and $\operatorname{Lip}(\cdot)$ denotes the Lipschitz seminorm.

\begin{ass}\label{Ass-main}
Suppose that $\xi_0 \in L^\infty(\mathbb{T}^2)$ and that $\sigma_1,\sigma_2,\dots,\sigma_d$ are divergence-free vector fields belonging to $C^{1,1}(\mathbb{T}^2;\mathbb{R}^2)$. Set
\[
L_\sigma:=\sum_{i=1}^d\|\sigma_i\|_{C^{1,1}}=\sum_{i=1}^d\Bigl(\|\sigma_i\|_{L^\infty}
+\|D\sigma_i\|_{L^\infty}+\operatorname{Lip}(D\sigma_i)\Bigr).
\]
\end{ass}

Fix $T>0$. We work on a filtered probability space $(\Omega,\mathcal{F},\mathbb{F}=(\mathcal{F}_t)_{t\in[0,T]},\mathbb{P})$ satisfying the usual assumptions.
Let $L = \{L(t), t\geq 0\}$ be an $\mathbb{R}^d$-valued pure-jump L\'evy process with Poisson random measure $N$ and L\'evy measure $\nu$, satisfying
\begin{align}\label{Ass-Levy}
\int_{\mathbb{R}^d} \big(1 \wedge |z|^2\big)\nu(\mathrm{d}z) < \infty.
\end{align}
Here we set $B = \{z\in\mathbb{R}^d: |z|\leq 1\}$, and the process $L_t = (L_t^1,\dots,L_t^d)$ admits the decomposition
\begin{align}\label{Eq-Levy}
L_t = \int_0^t\int_B z\,\widetilde N(\mathrm{d}s,\mathrm{d}z) + \int_0^t\int_{B^c} z\,N(\mathrm{d}s,\mathrm{d}z),
\end{align}
where $\widetilde N$ stands for the compensated Poisson random measure associated with $N$.

In what follows, we reformulate the Marcus integral $\sum_{i=1}^{d} \sigma_i \cdot \nabla \xi \diamond \mathrm{d} L^i$ into its Itô counterpart. To this end, we first introduce the associated transport equation.

Given a jump vector $z=\left(z_1, z_2, \ldots,z_d\right)\in \mathbb{R}^d$ and a real-valued function $f = \{f(x) : x\in\mathbb{T}^2\}$, let $G(t, z, f)$ denote the weak solution to the transport equation governed by the noise vector fields: for all $x\in \mathbb{T}^2$,
\begin{align*}
	\begin{aligned}
		& \frac{\partial G}{\partial t}(t, z, f)(x) = -\sum_{i=1}^{d} z_i \sigma_i(x) \cdot \nabla G(t, z, f)(x), \\
		& G(0, z, f)(x) = f(x).
	\end{aligned}
\end{align*}
The solution $G(t,z, f)$ describes the function $f$ advected along the flow induced by the vector field $\sum_{i=1}^d z_i \sigma_i$ over a time interval of length $t$.
We define the time-one evaluation of this solution via
\begin{align*}
	G(z, f)(\cdot) = G(1, z, f)(\cdot).
\end{align*}

For each $z\in\mathbb{R}^d$, let $\{\varphi_z^r\}_{r\in\mathbb{R}}$ denote the deterministic flow on $\mathbb{T}^2$ generated by the divergence-free vector field $\sum_{i=1}^{d} z_i \sigma_i$, satisfying
\begin{equation}\label{eq transport 02}
	\frac{\mathrm{d}}{\mathrm{d} r}\varphi_z^r(x) = \sum_{i=1}^{d} z_i \sigma_i\big(\varphi_z^r(x)\big),\quad \varphi_z^0(x)=x,\quad x\in\mathbb{T}^2.
\end{equation}
The characteristic representation gives, for $t\ge0$,
\begin{align}\label{flow-general}
	G(t,z,f)(\cdot) = f\big(\varphi_z^{-t}(\cdot)\big).
\end{align}
This identity holds almost everywhere for $f\in L^\infty(\mathbb T^2)$. The map $\varphi_z^{-t}$ is the inverse of $\varphi_z^t$:
\[
\varphi_z^{-t}\big(\varphi_z^{t}(x)\big) = \varphi_z^{t}\big(\varphi_z^{-t}(x)\big) = x,\quad \forall\,x\in\mathbb{T}^2.
\]
We write $\varphi_z := \varphi_z^1$ for brevity. Setting $t=1$ recovers
\begin{align}\label{flow-unit}
	G(z,f)(\cdot) = f\big(\varphi_z^{-1}(\cdot)\big).
\end{align}
With this notation above, \eqref{Eq-Euler} can formally be written in It\^o form as
\begin{align}\label{Eq-Ito}
	\mathrm{d} \xi(t, x)+u^{\xi}(t, x) \cdot \nabla \xi(t, x) \mathrm{d}t
	=& \int_B\big[G(z, \xi(t-))(x)-\xi(t-, x)\big] \tilde{N}(\mathrm{d}t, \mathrm{d}z) \nonumber\\
	& +\int_{B^{\mathrm{c}}}\big[G(z, \xi(t-))(x)-\xi(t-, x)\big] N(\mathrm{d}t, \mathrm{d}z) \nonumber\\
	& +\int_B\left[G(z, \xi(t))(x)-\xi(t, x)+\sum_{i=1}^{d} z_i \sigma_i(x) \cdot \nabla \xi(t, x)\right] \nu(\mathrm{d}z) \mathrm{d}t.
\end{align}
Substituting the identity \eqref{flow-unit}, we further rewrite \eqref{Eq-Ito} as
\begin{align*}
	\mathrm{d} \xi(t, x)+u^{\xi}(t, x) \cdot \nabla \xi(t, x) \mathrm{d}t
	=& \int_B\big[\xi(t-,\varphi_z^{-1}(x))-\xi(t-, x)\big] \tilde{N}(\mathrm{d}t, \mathrm{d}z) \\
	& +\int_{B^{\mathrm{c}}}\big[\xi(t-,\varphi_z^{-1}(x))-\xi(t-, x)\big] N(\mathrm{d}t, \mathrm{d}z) \\
	& +\int_B\left[\xi(t,\varphi_z^{-1}(x))-\xi(t, x)+\sum_{i=1}^{d} z_i \sigma_i(x) \cdot \nabla \xi(t, x)\right] \nu(\mathrm{d}z) \mathrm{d}t.
\end{align*}

We next introduce auxiliary notation and then state the definition of weak solutions to the stochastic Euler equation.

\begin{defi}
A function $\xi\in L^\infty([0,T]\times\mathbb{T}^2\times\Omega)$ is said to be $\mathbb{F}$-weakly progressively measurable if, for all $f\in L^1(\mathbb{T}^2)$, the real-valued process
\[
t\mapsto \langle \xi(t),f\rangle
=\int_{\mathbb{T}^2}\xi(t,x)f(x)\,\mathrm{d}x
\]
is $\mathbb{F}$-progressively measurable.
\end{defi}

\begin{defi}\label{Def-weak-solution}
Let $\xi\in L^\infty([0,T]\times\mathbb{T}^2\times\Omega)$ be $\mathbb{F}$-weakly progressively measurable. We call $\xi$ a weak $L^\infty$ solution to the stochastic Euler equation \eqref{Eq-Euler} provided that, for every test function $\phi\in C^\infty(\mathbb{T}^2)$, the identity
\begin{align}\label{Eq-Ito-weak}
\langle \xi(t),\phi\rangle
=&\langle \xi_0,\phi\rangle
+\int_0^t\langle \xi(s),u^\xi_s\cdot\nabla\phi\rangle\,\mathrm{d}s
+\int_0^t\int_B\langle \xi(s-),\phi\circ\varphi_z-\phi\rangle\,\widetilde N(\mathrm{d}s,\mathrm{d}z)\nonumber\\
&+\int_0^t\int_{B^\mathrm{c}}\langle \xi(s-),\phi\circ\varphi_z-\phi\rangle\,N(\mathrm{d}s,\mathrm{d}z)\nonumber\\
&+\int_0^t\int_B
\left\langle \xi(s),\phi\circ\varphi_z-\phi
-\sum_{i=1}^d z_i\sigma_i\cdot\nabla\phi\right\rangle\nu(\mathrm{d}z)\,\mathrm{d}s
\end{align}
holds $\mathbb{P}$-almost surely for all $t\in[0,T]$.
Implicit in this definition is that for each $\phi\in C^\infty(\mathbb{T}^2)$, the process $t\mapsto\langle\xi(t),\phi\rangle$ possesses an $\mathbb{F}$-adapted c\'{a}dl\'{a}g modification.
\end{defi}

\begin{thm}\label{Thm-main-intro}
Under Assumption \ref{Ass-main}, the stochastic Euler equation \eqref{Eq-Euler} admits a unique weak $L^\infty$ solution in the sense of Definition \ref{Def-weak-solution}.
\end{thm}

To prove Theorem \ref{Thm-main-intro}, we first construct the flow that transports the initial vorticity. Writing the velocity as the Biot--Savart convolution of the transported vorticity leads to the nonlocal characteristic equation
\begin{align}\label{Eq-Flow}
\Phi_t(x)=x+\int_0^t\int_{\Ttwo}K\big(\Phi_s(x)-\Phi_s(y)\big)\xi_0(y)\,\mathrm{d}y\,\mathrm{d}s
+\sum_{i=1}^d\int_0^t\sigma_i(\Phi_{s-}(x))\diamond\,\mathrm{d}L_s^i,
\qquad x\in\Ttwo.
\end{align}
Its drift is given by
\[
u_t^\Phi(x)=\int_{\Ttwo}K\big(x-\Phi_t(y)\big)\xi_0(y)\,\mathrm{d}y,
\]
and thus depends on the whole flow. The corresponding existence and uniqueness result is stated below; the precise notion of stochastic c\`adl\`ag flow is given in Definition \ref{Def-flow}.

\begin{thm}\label{Thm-flow}
Under Assumption \ref{Ass-main}, equation \eqref{Eq-Flow} admits a unique measure-preserving stochastic c\`adl\`ag flow $\Phi$. For each $T>0$, the flow is spatially H\"older continuous, uniformly in $t\in[0,T]$, with a deterministic positive exponent and an almost surely finite random constant.
\end{thm}

The vorticity is recovered from this flow by the transport identity
\begin{align}\label{Eq-xi-flow}
\langle\xi_t,\varphi\rangle
=\int_{\Ttwo}\xi_0(x)\varphi(\Phi_t(x))\,\mathrm{d}x,
\qquad t\in[0,T],\quad\varphi\in C^\infty(\Ttwo),
\end{align}
which holds outside one null set. Measure preservation gives $\|\xi_t\|_{L^\infty}\le\|\xi_0\|_{L^\infty}$ for every $t\in[0,T]$.

Section 2 collects the estimates for the Marcus maps, the Biot--Savart kernel and the Osgood comparison used to construct the flow in Section 3. In Section 4 we establish the connection with the vorticity equation in both directions: \eqref{Eq-xi-flow} defines a weak solution, and every bounded weak solution has this representation. These two assertions prove Theorem \ref{Thm-main-intro}.

\noindent\textbf{Notation.} Throughout the paper, $|\cdot|$ stands for the Euclidean norm on $\mathbb{R}^2$. For any $2\times 2$ matrix $A$, we define its operator norm by $\|A\| := \sup_{|v|=1}|Av|$, which satisfies the standard bounds $|Av|\le\|A\|\,|v|$ and $\|AB\|\le\|A\|\,\|B\|$. Given a matrix-valued field $M$ on $\mathbb{T}^2$, we let
\[
\|M\|_{L^\infty} := \sup_{x\in\mathbb{T}^2}\|M(x)\|,
\]
and $\operatorname{Lip}(M)$ denotes the Lipschitz constant of $M$ with respect to the above norms.

As in the Lagrangian estimates of \cite{BFM-16}, we extend the coefficients periodically to $\mathbb R^2$ and estimate the lifted characteristics using the Euclidean norm $|\cdot|$. We retain the same notation for a flow and its lift. The initial lift fixes each trajectory, and at a Marcus jump the auxiliary curve $r\mapsto\varphi_z^r$ determines its continuation. In particular, all differences between trajectories below are understood in this sense.

\section{Preliminaries}

We begin with estimates for the Marcus jump maps. Recall that $\varphi_z := \varphi_z^1$, where $\{\varphi_z^r\}_{r\geq0}$ denotes the flow solving \eqref{eq transport 02}.
\begin{lem}\label{Lem-jump-map}
For all $z\in\mathbb{R}^d$, the map $\varphi_z$ obeys the following estimates for every $x,y\in\mathbb{T}^2$:
\begin{align}
|\varphi_z(x)-\varphi_z(y)|&\le e^{L_\sigma |z|}|x-y|,\label{Eq-varphiLip}\\
\big|(\varphi_z(x)-x)-(\varphi_z(y)-y)\big|&\le \big(e^{L_\sigma |z|}-1\big)|x-y|.\label{Eq-varphiIncr}
\end{align}
Here $L_\sigma$ is the constant introduced in Assumption \ref{Ass-main}. Moreover, there exists a constant $C_\sigma$ such that
\begin{align}\label{Eq-RzSup}
\left|\varphi_z(x)-x-\sum_{i=1}^d z_i\sigma_i(x)\right|\le C_\sigma |z|^2,
\end{align}
and whenever $|z|\le 1$,
\begin{align}\label{Eq-RzLip}
\left|\left(\varphi_z(x)-x-\sum_{i=1}^d z_i\sigma_i(x)\right)
-\left(\varphi_z(y)-y-\sum_{i=1}^d z_i\sigma_i(y)\right)\right|
\le C_\sigma |z|^2|x-y|.
\end{align}
Lastly, $\varphi_z$ is measure-preserving; equivalently, for every continuous function $g\in C(\mathbb{T}^2)$,
\begin{align}\label{Eq-varphi-preserves}
\int_{\mathbb{T}^2}g(\varphi_z(x))\,\mathrm{d}x=\int_{\mathbb{T}^2}g(x)\,\mathrm{d}x.
\end{align}
\end{lem}

\begin{proof}
Since $\{\varphi_z^r\}_{r\ge0}$ denotes the flow solving \eqref{eq transport 02}, for all $x,y\in\mathbb{T}^2$,
\[
\varphi_z^r(x)-\varphi_z^r(y) = x-y + \int_0^r \bigl[V_z(\varphi_z^s(x))-V_z(\varphi_z^s(y))\bigr]\,\mathrm{d}s.
\]
Here we define
\[
V_z(x):=\sum_{i=1}^d z_i\sigma_i(x).
\]
Observe that
\begin{align}\label{Eq-DVz-bound}
DV_z(x)=\sum_{i=1}^d z_i D\sigma_i(x),
\qquad
\|DV_z\|_{L^\infty}\le \sum_{i=1}^d |z_i|\,\|D\sigma_i\|_{L^\infty}
\le L_\sigma |z|,
\end{align}
and for arbitrary $a,b\in\mathbb{T}^2$,
\begin{align}\label{Eq-LipDVz}
\|DV_z(a)-DV_z(b)\|
\le \sum_{i=1}^d|z_i|\,\|D\sigma_i(a)-D\sigma_i(b)\|
\le \biggl(\sum_{i=1}^d|z_i|\operatorname{Lip}(D\sigma_i)\biggr)|a-b|
\le L_\sigma|z|\,|a-b|.
\end{align}
It then follows that
\begin{align*}
|\varphi_z^r(x)-\varphi_z^r(y)|
&\le |x-y| + \int_0^r \bigl|V_z(\varphi_z^s(x))-V_z(\varphi_z^s(y))\bigr|\,\mathrm{d}s \\
&\le |x-y| + \int_0^r \|DV_z\|_{L^\infty}\,|\varphi_z^s(x)-\varphi_z^s(y)|\,\mathrm{d}s \\
&\le |x-y| + L_\sigma|z| \int_0^r |\varphi_z^s(x)-\varphi_z^s(y)|\,\mathrm{d}s.
\end{align*}
An application of Gronwall's inequality yields, for every $0\le r\le 1$,
\begin{align*}
|\varphi_z^r(x)-\varphi_z^r(y)|
\le e^{rL_\sigma |z|}|x-y|
\le e^{L_\sigma |z|}|x-y|.
\end{align*}
In particular, setting $r=1$ recovers exactly the bound recorded in \eqref{Eq-varphiLip}.

Combining the bound from \eqref{Eq-DVz-bound}, the preceding Lipschitz estimate for $\varphi_z^r$, and the identity
\begin{align}
(\varphi_z(x)-x)-(\varphi_z(y)-y)
=\int_0^1\left[V_z(\varphi_z^r(x))-V_z(\varphi_z^r(y))\right]\mathrm{d}r,
\end{align}
we deduce
\begin{align}
\big|(\varphi_z(x)-x)-(\varphi_z(y)-y)\big|
\le \int_0^1 L_\sigma |z|\,e^{rL_\sigma |z|}|x-y|\,\mathrm{d}r 
=\bigl(e^{L_\sigma |z|}-1\bigr)|x-y|.
\end{align}
This proves the estimate \eqref{Eq-varphiIncr}.

Since $\varphi_z = \varphi_z^1$, we write
\[
\varphi_z(x)-x-V_z(x)=\int_0^1\bigl[V_z(\varphi_z^r(x))-V_z(x)\bigr]\mathrm{d}r.
\]
Combining \eqref{Eq-DVz-bound} with the estimate below, for all $z\in\mathbb{R}^d$,
\begin{align}
|\varphi_z^r(x)-x|
\le \int_0^r |V_z(\varphi_z^\theta(x))|\mathrm{d}\theta
\le r\|V_z\|_{L^\infty}
\le rL_\sigma |z|. \label{Eq-jump-displacement}
\end{align}
we obtain, for every $z\in\mathbb{R}^d$,
\begin{align}
|\varphi_z(x)-x-V_z(x)|
\le \int_0^1
\|DV_z\|_{L^\infty}\,
|\varphi_z^r(x)-x|\mathrm{d}r 
\le \int_0^1 \big(L_\sigma|z|\big)\big(rL_\sigma|z|\big)\mathrm{d}r 
=\tfrac12 L_\sigma^2 |z|^2 .
\end{align}
This yields the bound in \eqref{Eq-RzSup}.

We now turn to the proof of \eqref{Eq-RzLip}. Define
\[
R_z(x):=\varphi_z(x)-x-V_z(x)=\varphi_z(x)-x-\sum_{i=1}^d z_i\sigma_i(x),
\]
and
\[
DR_z(x)=D\varphi_z(x)-I-DV_z(x).
\]
Our target bound reads
\begin{eqnarray}\label{eq 2026080104}
    \|DR_z\|_{L^\infty}\le C_\sigma |z|^2,\quad \forall |z|\le 1,
\end{eqnarray}
where $C_\sigma = L_\sigma^2 e^{L_\sigma}$.
Once this inequality is established, the Lipschitz property
\[
|R_z(x)-R_z(y)|\le\|DR_z\|_{L^\infty}\,|x-y|
\]
immediately yields \eqref{Eq-RzLip}. It thus suffices to verify estimate \eqref{eq 2026080104}.

Observe the identity
\begin{eqnarray}\label{eq 2026080103}
D\varphi_z^r(x) = I + \int_0^r DV_z(\varphi_z^s(x))\,D\varphi_z^s(x)\,\mathrm{d}s,
\end{eqnarray}
which gives
\[
\|D\varphi_z^r(x)\| \le 1 + \int_0^r \|DV_z\|_{L^\infty}\,\|D\varphi_z^s(x)\|\,\mathrm{d}s.
\]
Combining Gronwall's lemma with \eqref{Eq-DVz-bound}, we obtain
\begin{align}\label{Eq-Jr-bound}
\|D\varphi_z^r(x)\|\le \exp\left(\int_0^r\|DV_z\|_{L^\infty}\mathrm{d}\theta\right)\le e^{L_\sigma|z|r}\le e^{L_\sigma},
\qquad\forall |z|\le1,\ r\in[0,1].
\end{align}
Using \eqref{eq 2026080103} together with \eqref{Eq-Jr-bound}, we further deduce, for $|z|\le1$,
\begin{align}\label{Eq-Jr-minus-I}
\|D\varphi_z^r(x)-I\|
&\le\int_0^r L_\sigma|z|e^{L_\sigma|z|s}\,\mathrm ds
=e^{L_\sigma|z|r}-1
\le L_\sigma|z|\,r e^{L_\sigma}.
\end{align}

We rewrite $DR_z(x)$ as the integral representation
\[
DR_z(x)=\int_0^1\bigl[DV_z(\varphi_z^r(x))D\varphi_z^r(x)-DV_z(x)\bigr]\mathrm{d}r.
\]
Combining \eqref{Eq-DVz-bound}, \eqref{Eq-LipDVz}, \eqref{Eq-jump-displacement}, \eqref{Eq-Jr-bound}, and \eqref{Eq-Jr-minus-I}, for all $|z|\le1$ we compute
\begin{align*}
\|DR_z(x)\|
&\le\int_0^1\bigl\|\bigl(DV_z(\varphi_z^r(x))-DV_z(x)\bigr)D\varphi_z^r(x)\bigr\|\mathrm{d}r
+\int_0^1\bigl\|DV_z(x)\bigl(D\varphi_z^r(x)-I\bigr)\bigr\|\mathrm{d}r\nonumber\\
&\le\int_0^1 \operatorname{Lip}(DV_z)\,|\varphi_z^r(x)-x|\,\|D\varphi_z^r(x)\|\,\mathrm{d}r
+\int_0^1\|DV_z\|_{L^\infty}\,\|D\varphi_z^r(x)-I\|\,\mathrm{d}r\nonumber\\
&\le\int_0^1 \big(L_\sigma|z|\big)\big(L_\sigma|z|r\big)\,e^{L_\sigma}\,\mathrm{d}r
+\int_0^1 \big(L_\sigma|z|\big)\big(L_\sigma|z|\,e^{L_\sigma}r\big)\,\mathrm{d}r\nonumber\\
&= C_\sigma|z|^2,
\end{align*}
where $C_\sigma=L_\sigma^2 e^{L_\sigma}$.
This completes the proof of \eqref{eq 2026080104}, and consequently the estimate \eqref{Eq-RzLip} follows.

Finally, since $V_z$ is divergence-free, Liouville’s formula implies $\det D\varphi_z^r(x) \equiv 1$. As a result, each map $\varphi_z^r$ preserves the Lebesgue measure, which establishes identity \eqref{Eq-varphi-preserves}.

\end{proof}

The estimates for the drift come from the Biot--Savart kernel $K$. For bounded vorticity, they give a uniform velocity bound and the log-Lipschitz modulus needed to compare characteristics. We recall these bounds from \cite[Lemma 2.17 and Corollary 2.18]{BFM-16}.
\begin{lem}
There exists a constant $L_K > 0$ such that for every $w\in L^\infty(\mathbb{T}^2)$,
\begin{align}\label{Eq-logLip}
\|K*w\|_{L^\infty} &\le L_K\|w\|_{L^\infty},\\
\int_{\mathbb{T}^2} | K(x-y)-K(x'-y)| \,\mathrm{d}y  &\le L_K\gamma(|x-x'|),\quad \forall\,x,x'\in\mathbb{T}^2,
\end{align}
where
\[
\gamma(r)=r(1-\log r)\mathbf{1}_{(0,1/e)}(r)+\left(r+\frac{1}{e}\right)\mathbf{1}_{[1/e,\infty)}(r).
\]
We set $\gamma(0)=0$. The function $\gamma$ is increasing and concave. Moreover, for any $\varepsilon\in(0,1/e)$, we have the uniform bound
\begin{align}\label{Eq-gamma-eps}
\gamma(r)\le -r\log\varepsilon+\varepsilon,\qquad \forall\,r\ge0,
\end{align}
and for all $p\ge1$ and $r\ge0$,
\begin{align}\label{Eq-gamma-p}
r^{p-1}\gamma(r)\le 2\gamma(r^p).
\end{align}
\end{lem}

\begin{lem}\label{Lem-osgood}
Let $\lambda>0$, and suppose $f:[0,T]\to[0,\infty)$ is measurable and locally integrable satisfying
\begin{align}\label{Eq-osgood-ineq}
f(t)\le z_0+\lambda\int_0^t\gamma(f(s))\,\mathrm{d}s,\qquad t\in[0,T],
\end{align}
for some constant $z_0\ge 0$.
Assume $z_0$ satisfies
\begin{align}\label{Eq-osgood-smallness}
0\le z_0\le \exp\bigl(1-2e^{\lambda T}\bigr),
\end{align}
then
\begin{align}\label{Eq-osgood}
f(t)\le e\, z_0^{\,e^{-\lambda t}},\qquad t\in[0,T].
\end{align}
In the special case $z_0=0$, the preceding bound implies $f\equiv 0$ on $[0,T]$.
\end{lem}

\begin{proof}
It suffices to prove the estimate for $z_0>0$. If $z_0=0$, the same integral inequality holds with any positive $\eta$ in place of $z_0$; applying the positive-data estimate and letting $\eta\downarrow0$ gives $f\equiv0$. We first establish the comparison estimate for positive data.

For any $\lambda>0$ and $z_0\in(0,1/e]$, consider the integral equation
\begin{align}\label{Eq-osgood-ode}
z_\lambda(t,z_0)=z_0+\lambda\int_0^t\gamma\bigl(z_\lambda(s,z_0)\bigr)\mathrm{d}s.
\end{align}
The function $z_\lambda$ is uniquely determined and admits the explicit representation
\begin{align}\label{Eq-osgood-explicit}
z_\lambda(t,z_0)
=e^{1-e^{-\lambda t}}z_0^{e^{-\lambda t}}\mathbf 1_{\{t<t_0\}}
+\left(2e^{-1}e^{\lambda(t-t_0)}-e^{-1}\right)\mathbf 1_{\{t\ge t_0\}},
\end{align}
where
\[
t_0=t_0(\lambda,z_0):=\frac{1}{\lambda}\log\left(\frac{1-\log z_0}{2}\right)
\]
denotes the time instant at which $z_\lambda(t_0,z_0)=1/e$. If the smallness condition \eqref{Eq-osgood-smallness} holds, then $t_0\ge T$. Consequently, under \eqref{Eq-osgood-smallness}, the identity
\[
z_\lambda(t,z_0)=e^{1-e^{-\lambda t}}z_0^{e^{-\lambda t}}
\]
holds for all $t\in[0,T]$, which yields $z_\lambda(t,z_0)\le e\,z_0^{e^{-\lambda t}}$ for every $t\in[0,T]$.

With this preliminary estimate in hand, we proceed to prove the lemma.

Define
\[
b(t):=z_0+\lambda\int_0^t\gamma(f(s))\,\mathrm{d}s.
\]
By definition, $f(t)\le b(t)$ for all $t\in[0,T]$. Since $\gamma$ is nondecreasing, for almost every $t\in[0,T]$ we have
\[
b'(t)=\lambda\gamma(f(t))\le \lambda\gamma(b(t)).
\]
An application of the standard scalar differential comparison principle gives $b(t)\le z_\lambda(t,z_0)$ for all $t\in[0,T]$. Under the smallness condition \eqref{Eq-osgood-smallness}, the previously derived explicit bound $z_\lambda(t,z_0)\le e\,z_0^{\,e^{-\lambda t}}$ immediately recovers inequality \eqref{Eq-osgood}.
\end{proof}

\section{A regular stochastic c\`adl\`ag flow}

In this section we construct the flow of Theorem \ref{Thm-flow}. The drift in \eqref{Eq-Flow} depends on the whole flow, so we first solve the equation with a prescribed bounded, log-Lipschitz velocity. We then use this linear construction to obtain the nonlinear flow by iteration. We use the following notion of flow.
\begin{defi}\label{Def-flow}
A map $\psi:[0,T]\times\mathbb{T}^2\times\Omega\to\mathbb{T}^2$ is called a stochastic c\`adl\`ag flow if it is jointly measurable, for every $x\in\Ttwo$ the process $t\mapsto\psi_t(x)$ is $\mathbb F$-adapted (and hence progressively measurable because it is c\`adl\`ag), and there exists an event $\Omega_0$ of probability one such that, for every $\omega\in\Omega_0$,
\begin{enumerate}
\item for every $x\in\Ttwo$, the path $t\mapsto\psi_t(x,\omega)$ is c\`adl\`ag;
\item for every $t\in[0,T]$, the map $x\mapsto\psi_t(x,\omega)$ is continuous.
\end{enumerate}
The flow $\psi$ is said to be measure-preserving if there exists an event $\Omega_1\subseteq\Omega$ with $\mathbb{P}(\Omega_1)=1$ such that, for every $\omega\in\Omega_1$, every $t\in[0,T]$, and all $g\in C(\mathbb{T}^2)$,
\begin{align}\label{Eq-measure-testing}
\int_{\mathbb{T}^2}g\big(\psi_t(x,\omega)\big)\,\mathrm{d}x=\int_{\mathbb{T}^2}g(x)\,\mathrm{d}x .
\end{align}
\end{defi}
We impose the following regularity assumption on the velocity field $u$.
\begin{ass}\label{Assumption 080101}
Assume that $u$ is progressively measurable and divergence-free in the distributional sense. There is a constant $L_u>0$ such that, for $(\mathrm dt\otimes\P)$-almost every $(t,\omega)$ and all $x,y\in\Ttwo$,
\begin{align}\label{Eq-u-ass}
|u_t(x,\omega)|\le L_u,\qquad
|u_t(x,\omega)-u_t(y,\omega)|\le L_u\gamma(|x-y|).
\end{align}
\end{ass}

For the preliminary construction, we also impose an auxiliary moment condition on the large jumps.
\begin{ass}\label{Ass-main-0801}
There exists an exponent $p_H>2$ such that
\begin{align}\label{Ass-pH}
\int_{B^c}e^{p_H L_\sigma|z|}\,\nu(\mathrm{d}z)<\infty.
\end{align}
\end{ass}

In Subsection~3.1 we construct a measure-preserving stochastic flow $X^u$ for a prescribed velocity $u$ satisfying Assumption~\ref{Assumption 080101}. Its trajectories solve
\begin{align}\label{Eq-linear}
X_t^x=x+\int_0^t u_s(X_s^x)\,\mathrm{d}s
+\sum_{i=1}^d\int_0^t\sigma_i(X_{s-}^x)\diamond\,\mathrm{d}L_s^i,
\qquad x\in\mathbb{T}^2.
\end{align}
The linear construction gives a solution map for the nonlinear equation. Indeed, given a measure-preserving stochastic flow $\psi$, set
\begin{align}\label{Eq-u-psi}
u^\psi_t(x)=\int_{\mathbb{T}^2}K\big(x-\psi_t(y)\big)\xi_0(y)\,\mathrm{d}y.
\end{align}
Let $\mathcal G(\psi):=X^{u^\psi}$ stand for the solution flow to \eqref{Eq-linear} generated by $u=u^\psi$. Solving the original nonlinear equation \eqref{Eq-Flow} is equivalent to finding a fixed point of the operator $\mathcal G$. We shall construct such a fixed point by iteration in Subsection~3.2. In Subsection~3.3 we show that the flows corresponding to different cutoffs agree before the first jump omitted by either cutoff. This agreement allows us to piece them together into a flow for the original driver.

Assumption~\ref{Ass-main-0801} is used for the moment estimates in Subsection~3.1 and the fixed-point construction in Subsection~3.2. In Subsection 3.3, uniqueness allows us to identify the flows with different cutoffs before the first omitted jump and thereby extend the construction to a general L\'evy measure.

\subsection{The linear Marcus equation}

Throughout this subsection, we work under Assumptions \ref{Assumption 080101} and \ref{Ass-main-0801}.

The It\^o form of \eqref{Eq-linear} is
\begin{align}\label{Eq-linear-Ito}
X_t^x
=&x+\int_0^t u_s(X_s^x)\,\mathrm{d}s
+\int_0^t\int_B\big[\varphi_z(X_{s-}^x)-X_{s-}^x\big]\,\widetilde N(\mathrm{d}s,\mathrm{d}z)
+\int_0^t\int_{B^c}\big[\varphi_z(X_{s-}^x)-X_{s-}^x\big]\,N(\mathrm{d}s,\mathrm{d}z)\nonumber\\
&+\int_0^t\int_B\left[\varphi_z(X_s^x)-X_s^x-\sum_{i=1}^d z_i\sigma_i(X_s^x)\right]\nu(\mathrm{d}z)\,\mathrm{d}s .
\end{align}

We begin by estimating the distance between two solutions starting from different points.

\begin{lem}\label{Lem-space-time}
Let $p\in[2,p_H]$, and let $X^x$ and $X^y$ be solutions to \eqref{Eq-linear-Ito} starting from $x$ and $y$, respectively. There exists a constant $C>0$, independent of $x,y$, such that
\begin{align}\label{Eq-space-max-est}
\mathbb{E}\left[\sup_{r\in[0,t]}|X_r^x-X_r^y|^p\right]
\leq C|x-y|^{p e^{-2L_ut}},
\qquad t\in[0,T].
\end{align}
Here the constant  depends only on $p$, $T$, $L_u$, $L_\sigma$, $\int_B|z|^2\nu(\mathrm{d}z)$ and the moment in \eqref{Ass-pH}.
\end{lem}

\begin{proof}
Set
\begin{align}\label{eq_HR}
H_z(w):=\varphi_z(w)-w,
\qquad
R_z(w):=\varphi_z(w)-w-\sum_{i=1}^d z_i\sigma_i(w).
\end{align}
Subtracting the equations satisfied by $X^x$ and $X^y$ in \eqref{Eq-linear-Ito}, we obtain
\begin{align*}
X_t^x-X_t^y
=&\,x-y
+\int_0^t\bigl(u_s(X_s^x)-u_s(X_s^y)\bigr)\,\mathrm{d}s\\
&+\int_0^t\int_B
\bigl(H_z(X_{s-}^x)-H_z(X_{s-}^y)\bigr)
\,\widetilde N(\mathrm{d}s,\mathrm{d}z)\\
&+\int_0^t\int_{B^c}
\bigl(H_z(X_{s-}^x)-H_z(X_{s-}^y)\bigr)
\,N(\mathrm{d}s,\mathrm{d}z)\\
&+\int_0^t\int_B
\bigl(R_z(X_s^x)-R_z(X_s^y)\bigr)
\,\nu(\mathrm{d}z)\,\mathrm{d}s.
\end{align*}
Note that
\[
X_s^x-X_s^y+H_z(X_s^x)-H_z(X_s^y)
=\varphi_z(X_s^x)-\varphi_z(X_s^y).
\]
By It\^o's formula, we have 
\begin{align}\label{Eq-space-Ito-full}
|X_t^x-X_t^y|^p
=&\,|x-y|^p
+\int_0^t p|X_s^x-X_s^y|^{p-2}(X_s^x-X_s^y)
\cdot\bigl(u_s(X_s^x)-u_s(X_s^y)\bigr)\,\mathrm{d}s\nonumber\\
&+\int_0^t\int_B
\Bigl[|\varphi_z(X_{s-}^x)-\varphi_z(X_{s-}^y)|^p
-|X_{s-}^x-X_{s-}^y|^p\Bigr]
\,\widetilde N(\mathrm{d}s,\mathrm{d}z)\nonumber\\
&+\int_0^t\int_B
\Bigl[|\varphi_z(X_s^x)-\varphi_z(X_s^y)|^p
-|X_s^x-X_s^y|^p\nonumber\\
&\hspace{4.5em}
-p|X_s^x-X_s^y|^{p-2}(X_s^x-X_s^y)
\cdot\bigl(H_z(X_s^x)-H_z(X_s^y)\bigr)\Bigr]
\nu(\mathrm{d}z)\,\mathrm{d}s\nonumber\\
&+\int_0^t\int_{B^c}
\Bigl[|\varphi_z(X_{s-}^x)-\varphi_z(X_{s-}^y)|^p
-|X_{s-}^x-X_{s-}^y|^p\Bigr]
\,N(\mathrm{d}s,\mathrm{d}z)\nonumber\\
&+\int_0^t p|X_s^x-X_s^y|^{p-2}(X_s^x-X_s^y)\cdot
\left(\int_B\bigl(R_z(X_s^x)-R_z(X_s^y)\bigr)
\nu(\mathrm{d}z)\right)\mathrm{d}s.
\end{align}
Define $r=|X_s^x-X_s^y|$. By the
Cauchy--Schwarz inequality and \eqref{Eq-u-ass},
\[
\begin{aligned}
&p\Bigl||X_s^x-X_s^y|^{p-2}(X_s^x-X_s^y)
  \cdot\bigl(u_s(X_s^x)-u_s(X_s^y)\bigr)\Bigr|\\
&\qquad\le p r^{p-1}\bigl|u_s(X_s^x)-u_s(X_s^y)\bigr|
 \le p L_u r^{p-1}\gamma(r).
\end{aligned}
\]
If $0<r\le e^{-1}$, then $r^p\le e^{-1}$ since $p\ge2$.
Hence the definition of $\gamma$ gives
\[
\begin{aligned}
p r^{p-1}\gamma(r)
&=p r^p(1-\log r)\\
&=r^p(1-\log r^p)+(p-1)r^p\\
&=\gamma(r^p)+(p-1)r^p.
\end{aligned}
\]
If $r>e^{-1}$, then $\gamma(r)=r+e^{-1}\le2r$, so that
\[
p r^{p-1}\gamma(r)\le 2p r^p.
\]
Combining the two bounds and noting that the drift term vanishes
when $r=0$, we obtain
\[
\begin{aligned}
&p\Bigl||X_s^x-X_s^y|^{p-2}(X_s^x-X_s^y)
  \cdot\bigl(u_s(X_s^x)-u_s(X_s^y)\bigr)\Bigr|
  \le L_u\gamma\bigl(|X_s^x-X_s^y|^p\bigr)
       +2pL_u|X_s^x-X_s^y|^p .
\end{aligned}
\]

For $a,b\in\mathbb R^2$, Taylor's formula gives
\begin{align}\label{Taylor's_formula}
\bigl||a+b|^p-|a|^p-p|a|^{p-2}a\cdot b\bigr|
\leq C_p\bigl(|a|^{p-2}|b|^2+|b|^p\bigr).
\end{align}
Taking $a=X_s^x-X_s^y$ and $b=H_z(X_s^x)-H_z(X_s^y)$, we obtain from \eqref{Eq-varphiIncr}, for $z\in B$,
\begin{align*}
&\Bigl||\varphi_z(X_s^x)-\varphi_z(X_s^y)|^p
-|X_s^x-X_s^y|^p\\
&\qquad
-p|X_s^x-X_s^y|^{p-2}(X_s^x-X_s^y)
\cdot\bigl(H_z(X_s^x)-H_z(X_s^y)\bigr)\Bigr|
\leq C_{p,\sigma}|z|^2|X_s^x-X_s^y|^p.
\end{align*}
Moreover, \eqref{Eq-RzLip} yields, for $z\in B$,
\[
p\Bigl||X_s^x-X_s^y|^{p-2}(X_s^x-X_s^y)
\cdot\bigl(R_z(X_s^x)-R_z(X_s^y)\bigr)\Bigr|
\leq C_{p,\sigma}|z|^2|X_s^x-X_s^y|^p.
\]

Let
\[
M_t:=\int_0^t\int_B\Bigl[|\varphi_z(X_{s-}^x)-\varphi_z(X_{s-}^y)|^p
-|X_{s-}^x-X_{s-}^y|^p\Bigr]\,
\widetilde N(\mathrm{d}s,\mathrm{d}z).
\]
Taking the supremum over $r\in[0,t]$ in \eqref{Eq-space-Ito-full} and using the preceding estimates, we obtain
\begin{align}\label{Eq-max-decomp}
\sup_{r\in[0,t]}|X_r^x-X_r^y|^p
\leq&\,|x-y|^p
+L_u\int_0^t\gamma(|X_s^x-X_s^y|^p)\,\mathrm{d}s\nonumber\\
&+\left(2pL_u+C_{p,\sigma}\int_B|z|^2\nu(\mathrm{d}z)\right)
\int_0^t|X_s^x-X_s^y|^p\,\mathrm{d}s\nonumber\\
&+\sup_{r\in[0,t]}|M_r|
+\int_0^t\int_{B^c}\Big||\varphi_z(X_{s-}^x)-\varphi_z(X_{s-}^y)|^p
-|X_{s-}^x-X_{s-}^y|^p\Big|
\,N(\mathrm{d}s,\mathrm{d}z).
\end{align}
For $z\in B$, estimates \eqref{Eq-varphiLip}--\eqref{Eq-varphiIncr} and the mean-value inequality imply
\begin{eqnarray*}
    &&\Big||\varphi_z(X_{s}^x)-\varphi_z(X_{s}^y)|^p
-|X_{s}^x-X_{s}^y|^p\Big|\\
&\leq& 
p\Big(|\varphi_z(X_{s}^x)-\varphi_z(X_{s}^y)|\vee |X_{s}^x-X_{s}^y|\Big)^{p-1}\Big||\varphi_z(X_{s}^x)-\varphi_z(X_{s}^y)|-|X_{s}^x-X_{s}^y|\Big|\\
&\leq& C_{p,\sigma}|z|\,|X_{s}^x-X_{s}^y|^p.
\end{eqnarray*}
Consequently, the Burkholder--Davis--Gundy inequality and Young's inequality give
\begin{align}\label{Eq-BDG-space}
\mathbb{E}\sup_{r\in[0,t]}|M_r|
&\leq C_p\mathbb{E}\left[
\left(\int_0^t\int_B\Big||\varphi_z(X_{s}^x)-\varphi_z(X_{s}^y)|^p
-|X_{s}^x-X_{s}^y|^p\Big|^2
\nu(\mathrm{d}z)\,\mathrm{d}s\right)^{1/2}\right]\nonumber\\
&\leq C_{p,\sigma}\left(\int_B|z|^2\nu(\mathrm dz)\right)^{1/2}
\mathbb{E}\left[
\left(\sup_{r\in[0,t]}|X_r^x-X_r^y|^p\right)^{1/2}
\left(\int_0^t|X_s^x-X_s^y|^p\,\mathrm{d}s\right)^{1/2}
\right]\nonumber\\
&\leq\frac12\mathbb{E}\left[
\sup_{r\in[0,t]}|X_r^x-X_r^y|^p\right]
+C_{p,\sigma}\left(\int_B|z|^2\nu(\mathrm dz)\right)\int_0^t
\mathbb{E}\left[\sup_{q\in[0,s]}|X_q^x-X_q^y|^p\right]
\mathrm{d}s.
\end{align}

For $z\in B^c$, \eqref{Eq-varphiLip} gives
\[
\Big||\varphi_z(X_{s}^x)-\varphi_z(X_{s}^y)|^p
-|X_{s}^x-X_{s}^y|^p\Big|
\leq\bigl(e^{pL_\sigma|z|}+1\bigr)|X_s^x-X_s^y|^p.
\]
Hence, by the compensation formula,
\begin{align*}
&\mathbb{E}\int_0^t\int_{B^c}\Big||\varphi_z(X_{s-}^x)-\varphi_z(X_{s-}^y)|^p
-|X_{s-}^x-X_{s-}^y|^p\Big|
\,N(\mathrm{d}s,\mathrm{d}z)\\
&\qquad\leq
\left(\int_{B^c}\bigl(e^{pL_\sigma|z|}+1\bigr)
\nu(\mathrm{d}z)\right)
\int_0^t\mathbb{E}\left[
\sup_{q\in[0,s]}|X_q^x-X_q^y|^p\right]\mathrm{d}s.
\end{align*}

Since $\gamma$ is increasing and concave, we have by Jensen's inequality,
\[
\mathbb E\gamma(|X_s^x-X_s^y|^p)
\le\gamma\left(\mathbb E\left[\sup_{r\in[0,s]}|X_r^x-X_r^y|^p\right]\right).
\]
Taking expectations in \eqref{Eq-max-decomp}, using \eqref{Eq-BDG-space} and absorbing half of the expected supremum into the left-hand side, we arrive at
\begin{align}\label{Eq-space-max-pre}
\mathbb E\left[\sup_{r\in[0,t]}|X_r^x-X_r^y|^p\right]
\leq&\,2|x-y|^p
+2L_u\int_0^t\gamma\left(\mathbb E\left[\sup_{r\in[0,s]}|X_r^x-X_r^y|^p\right]\right)\mathrm ds\nonumber\\
&+B_p\int_0^t\mathbb E\left[\sup_{r\in[0,s]}|X_r^x-X_r^y|^p\right]\mathrm ds,
\end{align}
where
\[
B_p=4pL_u+C_{p,\sigma}\int_B|z|^2\nu(\mathrm dz)
+2\int_{B^c}\bigl(e^{pL_\sigma|z|}+1\bigr)\nu(\mathrm dz).
\]

Set
\[
F(t)=e^{-B_pt}\mathbb E\left[\sup_{r\in[0,t]}|X_r^x-X_r^y|^p\right].
\]
Applying Gronwall's lemma to the term with coefficient $B_p$ in
\eqref{Eq-space-max-pre} gives
\[
F(t)\le 2|x-y|^p
+2L_u\int_0^t e^{-B_ps}\gamma\bigl(e^{B_ps}F(s)\bigr)\,\mathrm ds
\le 2|x-y|^p+2L_u\int_0^t\gamma(F(s))\,\mathrm ds,
\]
where the last inequality follows from the concavity of $\gamma$ and
$\gamma(0)=0$.

Choose $\delta>0$ such that
\[
2\delta^p\le \exp\bigl(1-2e^{2L_uT}\bigr).
\]
For $|x-y|\le\delta$, Lemma~\ref{Lem-osgood} applied to $F$ with
$z_0=2|x-y|^p$ and $\lambda=2L_u$ yields
\[
\mathbb E\left[\sup_{r\in[0,t]}|X_r^x-X_r^y|^p\right]
\le e^{1+B_pt}\bigl(2|x-y|^p\bigr)^{e^{-2L_ut}}
\le 2e^{1+B_pT}|x-y|^{p e^{-2L_ut}},
\qquad t\in[0,T].
\]
For $|x-y|\ge\delta$, using $\gamma(r)\le r+e^{-1}$ in \eqref{Eq-space-max-pre} and applying Gronwall's lemma, we obtain
\[
\mathbb E\left[\sup_{r\in[0,T]}|X_r^x-X_r^y|^p\right]
\le\bigl(2|x-y|^p+2L_uTe^{-1}\bigr)e^{(2L_u+B_p)T}.
\]
This proves \eqref{Eq-space-max-est}. 
\end{proof}

Lemma \ref{Lem-space-time} gives pathwise uniqueness by taking the same initial point in both solutions. Its moment estimate will also give spatial H\"older continuity on sufficiently short time intervals. To prove existence, we regularize the coefficients in space and first keep a cutoff on the large jumps. We shall compare the resulting smooth flows and pass to the limit.

Let $\rho\in C_c^\infty(\mathbb R^2)$ be a positive mollifier with support in $B_1(0)$ satisfying $\rho(x)=\rho(-x)$ and $\int_{\mathbb R^2}\rho(x)\dx=1$.
For $\varepsilon\in(0,1)$ set
$
\rho_\varepsilon(x)=\varepsilon^{-2}\rho(x/\varepsilon).
$
If $f$ is an integrable function on $\Ttwo$, we extend it periodically to $\mathbb R^2$ and define its periodic mollification by
\begin{align}\label{Eq-periodic-mollification}
f^\varepsilon(x)
=(f*\rho_\varepsilon)(x)
:=\int_{\mathbb R^2}\rho_\varepsilon(y)f(x-y)\dy.
\end{align}
For the random drift, convolution is performed only in the spatial variable:
$$
u^\varepsilon(t,x,\omega)
:=\int_{\mathbb R^2}\rho_\varepsilon(y)u(t,x-y,\omega)\dy.
$$
Then $u^\varepsilon$ is progressively measurable, and both $u^\varepsilon$ and $\sigma_i^\varepsilon:=\sigma_i*\rho_\varepsilon$ are divergence-free.
The assumptions on $u$ and $\sigma_i$ imply
\begin{align}\label{Eq-mollifier-errors}
\|u^\varepsilon-u\|_{L^\infty([0,T]\times\Ttwo\times\Omega)}
&\le L_u\int_{\mathbb R^2}\rho(y)\gamma(\varepsilon|y|)\dy,\nonumber\\
\sum_{i=1}^d\|\sigma_i^\varepsilon-\sigma_i\|_{L^\infty}
&\le \varepsilon\left(\int_{\mathbb R^2}|y|\rho(y)\dy\right)\sum_{i=1}^d\|\sigma_i\|_{\mathrm{Lip}},\nonumber\\
\sum_{i=1}^d\|D\sigma_i^\varepsilon-D\sigma_i\|_{L^\infty}
&\le \varepsilon\left(\int_{\mathbb R^2}|y|\rho(y)\dy\right)\sum_{i=1}^d\operatorname{Lip}(D\sigma_i).
\end{align}
For two regularization parameters, write
\begin{align}\label{Eq-theta-definitions}
\theta_u(\varepsilon,\delta):=\|u^\varepsilon-u^\delta\|_{L^\infty([0,T]\times\Ttwo\times\Omega)}, \ \
\theta_\sigma(\varepsilon,\delta)
:=\sum_{i=1}^d\left(
\|\sigma_i^\varepsilon-\sigma_i^\delta\|_{L^\infty}
+\|D\sigma_i^\varepsilon-D\sigma_i^\delta\|_{L^\infty}
\right).
\end{align}
These quantities satisfy
$$
\theta_u(\varepsilon,\delta)+\theta_\sigma(\varepsilon,\delta)\to0,\ \ \varepsilon,\delta\to0.
$$ 
The spatial moduli are preserved by convolution:
\begin{align}\label{Eq-uniform-mollified-moduli}
|u_t^\varepsilon(x)-u_t^\varepsilon(y)|
\le L_u\gamma(|x-y|),\ \
\sum_{i=1}^d|\sigma_i^\varepsilon(x)-\sigma_i^\varepsilon(y)|
\le L_\sigma|x-y|,
\end{align}
uniformly in $\varepsilon$.

For $\varepsilon\in(0,1)$ and $z\in\mathbb R^d$, set
\[
V_z^\varepsilon(x):=\sum_{i=1}^d z_i\sigma_i^\varepsilon(x),
\]
and let $\varphi_z^{\varepsilon,r}$ be the flow determined by
\begin{align}\label{Eq-mollified-Marcus-flow}
\frac{\mathrm d}{\mathrm dr}\varphi_z^{\varepsilon,r}(x)
=V_z^\varepsilon\bigl(\varphi_z^{\varepsilon,r}(x)\bigr),
\qquad \varphi_z^{\varepsilon,0}(x)=x.
\end{align}
We write $\varphi_z^\varepsilon=\varphi_z^{\varepsilon,1}$ and set
\begin{align}\label{Eq-HR-epsilon}
H_z^\varepsilon(x)
:=\varphi_z^\varepsilon(x)-x,\ \
R_z^\varepsilon(x)
:=\varphi_z^\varepsilon(x)-x-\sum_{i=1}^dz_i\sigma_i^\varepsilon(x).
\end{align}

\begin{lem}\label{Lem-smooth-map-comparison}
For all $\varepsilon,\delta\in(0,1)$, $a,b\in\Ttwo$, $z\in\mathbb R^d$ and $r\in[0,1]$,
\begin{align}\label{Eq-smooth-map-diff}
|\varphi_z^{\varepsilon,r}(a)-\varphi_z^{\delta,r}(b)|
\le e^{L_\sigma|z|r}|a-b|
+r|z|e^{L_\sigma|z|r}\theta_\sigma(\varepsilon,\delta),
\end{align}
and
\begin{align}\label{Eq-H-diff}
|H_z^\varepsilon(a)-H_z^\delta(b)|
\le (e^{L_\sigma|z|}-1)|a-b|
+|z|e^{L_\sigma|z|}\theta_\sigma(\varepsilon,\delta).
\end{align}
Moreover, for $z\in B$,
\begin{align}\label{Eq-R-diff}
|R_z^\varepsilon(a)-R_z^\delta(b)|
\le C_\sigma|z|^2\left(|a-b|+\theta_\sigma(\varepsilon,\delta)\right).
\end{align}
\end{lem}

\begin{proof}
By the definition of $\theta_\sigma(\varepsilon,\delta)$, for all $c,d\in\Ttwo$,
\begin{align*}
|V_z^\varepsilon(c)-V_z^\delta(d)|
&\le |V_z^\varepsilon(c)-V_z^\varepsilon(d)|
+|V_z^\varepsilon(d)-V_z^\delta(d)|
\le L_\sigma|z|\,|c-d|+|z|\theta_\sigma(\varepsilon,\delta).
\end{align*}
It follows from \eqref{Eq-mollified-Marcus-flow} that
\begin{align*}
|\varphi_z^{\varepsilon,r}(a)-\varphi_z^{\delta,r}(b)|
\le {}&|a-b|+r|z|\theta_\sigma(\varepsilon,\delta)
+L_\sigma|z|\int_0^r
|\varphi_z^{\varepsilon,s}(a)-\varphi_z^{\delta,s}(b)|\,\mathrm ds.
\end{align*}
Combined with Gronwall's lemma we obtain \eqref{Eq-smooth-map-diff}. Using \eqref{Eq-varphiIncr}, we have
\begin{align*}
|H_z^\varepsilon(a)-H_z^\delta(b)|
&\le |H_z^\varepsilon(a)-H_z^\varepsilon(b)|
+|\varphi_z^\varepsilon(b)-\varphi_z^\delta(b)|\\
&\le (e^{L_\sigma|z|}-1)|a-b|
+|z|e^{L_\sigma|z|}\theta_\sigma(\varepsilon,\delta).
\end{align*}
By \eqref{Eq-mollified-Marcus-flow} and Fubini's theorem
\begin{align}\label{eq_integral}
R_z^\varepsilon(a)=\int_0^1\bigl[V_z^\varepsilon(\varphi_z^{\varepsilon,r}(a))-V_z^\varepsilon(a)\bigr]\dr
=\int_0^1(1-r)
DV_z^\varepsilon\bigl(\varphi_z^{\varepsilon,r}(a)\bigr)
V_z^\varepsilon\bigl(\varphi_z^{\varepsilon,r}(a)\bigr)\,\mathrm dr.
\end{align}
The same identity holds with $\delta,b$ in place of $\varepsilon,a$. Since the $C^{1,1}$ bounds are preserved by convolution, we have
\begin{align*}
\|DV_z^\varepsilon(c)-DV_z^\delta(d)\|
&\le \operatorname{Lip}(DV_z^\varepsilon)|c-d|
+\|DV_z^\varepsilon-DV_z^\delta\|_{L^\infty}\\
&\le L_\sigma|z|\,|c-d|+|z|\theta_\sigma(\varepsilon,\delta).
\end{align*}
Combining this estimate with the corresponding bound for $V_z^\varepsilon(c)-V_z^\delta(d)$, we obtain
\begin{align*}
&\bigl|DV_z^\varepsilon(c)V_z^\varepsilon(c)
-DV_z^\delta(d)V_z^\delta(d)\bigr|\\
&\quad\le
\|DV_z^\varepsilon(c)-DV_z^\delta(d)\|\,|V_z^\varepsilon(c)|
+\|DV_z^\delta(d)\|\,|V_z^\varepsilon(c)-V_z^\delta(d)|\\
&\quad\le C_\sigma|z|^2\bigl(|c-d|+\theta_\sigma(\varepsilon,\delta)\bigr).
\end{align*}
For $|z|\le1$, combined \eqref{eq_integral} with \eqref{Eq-smooth-map-diff}, we have
\begin{align*}
|R_z^\varepsilon(a)-R_z^\delta(b)|
&\le C_\sigma|z|^2\int_0^1(1-r)
\bigl(|\varphi_z^{\varepsilon,r}(a)-\varphi_z^{\delta,r}(b)|
+\theta_\sigma(\varepsilon,\delta)\bigr)\,\mathrm dr\\
&\le C_\sigma|z|^2\bigl(|a-b|+\theta_\sigma(\varepsilon,\delta)\bigr),
\end{align*}
which proves \eqref{Eq-R-diff}.
\end{proof}

We keep a cutoff on the large jumps so that their contributions to the comparison estimates are integrable against $\nu$. For $R>1$, let
$$
\Gamma_R:=\{z\in\mathbb R^d:1<|z|\le R\}
$$
and define the truncated L\'evy process
\begin{align}\label{Eq-Levy-truncated}
L_t^R
:=\int_0^t\int_Bz\,\widetilde N(\ds,\dz)
+\int_0^t\int_{\Gamma_R}z\,N(\ds,\dz).
\end{align}
The corresponding smooth truncated flow is the solution of
\begin{align}\label{Eq-smooth-truncated-flow}
\psi_t^{\varepsilon,R}(x)
=&x+\int_0^t u_s^\varepsilon(\psi_s^{\varepsilon,R}(x))\ds
+\int_0^t\int_BH_z^\varepsilon(\psi_{s-}^{\varepsilon,R}(x))\widetilde N(\ds,\dz)\nonumber\\
&+\int_0^t\int_{\Gamma_R}H_z^\varepsilon(\psi_{s-}^{\varepsilon,R}(x))N(\ds,\dz)
+\int_0^t\int_BR_z^\varepsilon(\psi_s^{\varepsilon,R}(x))\nu(\dz)\ds.
\end{align}
For fixed $\varepsilon$ and $R$, all spatial coefficients in \eqref{Eq-smooth-truncated-flow} are smooth with bounded derivatives on the torus. Standard flow theory for canonical (Marcus) equations therefore gives a unique strong c\`adl\`ag solution and a stochastic flow of $C^1$-diffeomorphisms; see \cite{KPP95} and \cite[Chapter 3]{Kunita2019}.

To prove convergence of the smooth flows, we compare two regularizations driven by the same Poisson random measure. The errors in the drift and noise coefficients enter through the following quantity: for $p\in[2,p_H]$, define
\begin{align}\label{Eq-Theta-approx}
\Theta_{p,R}(\varepsilon,\delta)
:=&\ \theta_u(\varepsilon,\delta)^p
+\theta_\sigma(\varepsilon,\delta)^p
\int_B|z|^2\nu(\dz)
+\theta_\sigma(\varepsilon,\delta)^p
\int_{\Gamma_R}|z|^pe^{pL_\sigma|z|}\nu(\dz).
\end{align}

\begin{lem}\label{Lem-approx-cauchy}
Let $p\in[2,p_H]$ and $R>1$. There exists a constant $C>0$, independent of $\varepsilon,\delta,x,y$, such that
\begin{align}\label{Eq-lemma42-jump}
\sup_{r\in[0,t]}
\E\left|\psi_r^{\varepsilon,R}(x)-\psi_r^{\delta,R}(y)\right|^p
\le C
\left(|x-y|^p+\Theta_{p,R}(\varepsilon,\delta)\right)^{e^{-C t}}
\end{align}
for all $\varepsilon,\delta\in(0,1)$, $x,y\in\Ttwo$ and $t\in[0,T]$. Consequently, for fixed $R>1$ and $x\in\Ttwo$, the family
$
\left(\psi^{\varepsilon,R}(x)\right)_{\varepsilon\in(0,1)}
$
is a Cauchy sequence with respect to the norm
$
\|Y\|_{T,p}:=\sup_{t\in[0,T]}\left(\E|Y_t|^p\right)^{1/p}.
$
\end{lem}

\begin{proof}
Set
$$
X_t=\psi_t^{\varepsilon,R}(x),\qquad
Y_t=\psi_t^{\delta,R}(y),\qquad
Z_t=X_t-Y_t,
$$
and let
$$
F(t):=\E|Z_t|^p.
$$
Note that
$$
Z_{s}+H_z^\varepsilon(X_{s})-H_z^\delta(Y_{s})=\varphi_z^\varepsilon(X_{s})-\varphi_z^\delta(Y_{s})=:\Delta_{s,z}.
$$
Applying It\^o's formula to \eqref{Eq-smooth-truncated-flow} yields
\begin{align}\label{Eq-approx-Ito-full}
|Z_t|^p=&\,|Z_0|^p+\int_0^t p|Z_s|^{p-2}Z_s\cdot\bigl(u_s^\varepsilon(X_s)-u_s^\delta(Y_s)\bigr)\ds+\int_0^t\int_B\bigl[|\Delta_{s-,z}|^p-|Z_{s-}|^p\bigr]\widetilde N(\ds,\dz)\nonumber\\
&+\int_0^t\int_B\bigl[|\Delta_{s,z}|^p-|Z_{s}|^p
-p|Z_{s}|^{p-2}Z_{s}\cdot\bigl(H_z^\varepsilon(X_{s})-H_z^\delta(Y_{s})\bigr)\bigr]\nu(\dz)\ds\nonumber\\
&+\int_0^t\int_{\Gamma_R}\bigl[|\Delta_{s-,z}|^p-|Z_{s-}|^p\bigr]N(\ds,\dz)
+\int_0^t p|Z_s|^{p-2}Z_s\cdot\!\int_B\!\bigl(R_z^\varepsilon(X_s)-R_z^\delta(Y_s)\bigr)\nu(\dz)\,\ds .
\end{align}
We estimate the terms in this identity after taking expectations. The compensated martingale has zero expectation, and the integral over $\Gamma_R$ is handled by the compensation formula. For the drift, we separate the change in the spatial argument from the change in the regularization parameter:
\begin{align}
 u_t^\varepsilon(X_t)-u_t^\delta(Y_t)
=&\left[u_t^\varepsilon(X_t)-u_t^\varepsilon(Y_t)\right]
+\left[u_t^\varepsilon(Y_t)-u_t^\delta(Y_t)\right].
\end{align}
Using \eqref{Eq-uniform-mollified-moduli}, \eqref{Eq-theta-definitions}, Young's inequality, and the elementary bounds
\begin{align}\label{elementary-bounds}
r^{p-1}\gamma(r)\le C_p\gamma(r^p),
\qquad r^p\le\gamma(r^p), \qquad \forall r\geq0,
\end{align}
we obtain
\begin{align}\label{Eq-drift-approx-bound}
p\Big||Z_t|^{p-2}Z_t\cdot
\left(u_t^\varepsilon(X_t)-u_t^\delta(Y_t)\right)\Big|
\le C_p\gamma(|Z_t|^p)+C_p\theta_u(\varepsilon,\delta)^p.
\end{align}

By \eqref{Taylor's_formula}, we have
\begin{align}\label{Eq-taylor-p}
&|\Delta_{s,z}|^p-|Z_s|^p
-p|Z_s|^{p-2}Z_s\cdot\bigl(H_z^\varepsilon(X_s)-H_z^\delta(Y_s)\bigr)\nonumber\\*
&\qquad\le C_p\Bigl(
|Z_s|^{p-2}|H_z^\varepsilon(X_s)-H_z^\delta(Y_s)|^2
+|H_z^\varepsilon(X_s)-H_z^\delta(Y_s)|^p
\Bigr).
\end{align}
For $z\in B$, estimate \eqref{Eq-H-diff} yields
\begin{align*}
|H_z^\varepsilon(X_s)-H_z^\delta(Y_s)|
&\le (e^{L_\sigma|z|}-1)|Z_s|
+|z|e^{L_\sigma|z|}\theta_\sigma(\varepsilon,\delta)\\
&\le C_\sigma|z|\bigl(|Z_s|+\theta_\sigma(\varepsilon,\delta)\bigr).
\end{align*}
Since $|z|^p\le|z|^2$ on $B$, the right-hand side of \eqref{Eq-taylor-p} is controlled by $|z|^2\bigl(|Z_s|^p+\theta_\sigma(\varepsilon,\delta)^p\bigr)$. Indeed, for $p>2$, Young's inequality gives
$$
|Z_s|^{p-2}\theta_\sigma(\varepsilon,\delta)^2
\le\tfrac{p-2}{p}|Z_s|^p+\tfrac2p\theta_\sigma(\varepsilon,\delta)^p
\le|Z_s|^p+\theta_\sigma(\varepsilon,\delta)^p,
$$
and the case $p=2$ is immediate. Taking expectations and integrating over $B$, we obtain
\begin{align}\label{Eq-small-jump-approx-bound}
&\int_B\E\Bigl[
|\Delta_{s,z}|^p-|Z_{s}|^p
-p|Z_{s}|^{p-2}Z_{s}\cdot
\bigl(H_z^\varepsilon(X_{s})-H_z^\delta(Y_{s})\bigr)
\Bigr]\nu(\dz)\nonumber\\
&\qquad\le (C_{p,\sigma}\E|Z_{s}|^p
+C_{p,\sigma}\,\theta_\sigma(\varepsilon,\delta)^p)
\int_B|z|^2\nu(\dz)\nonumber\\
&\qquad\le (C_{p,\sigma}\gamma(F(s))
+C_{p,\sigma}\,\theta_\sigma(\varepsilon,\delta)^p)
\int_B|z|^2\nu(\dz),
\end{align}
where we used \eqref{elementary-bounds} and the inequality
$
\E|Z_{s}|^p\le\E\gamma(|Z_{s}|^p)\le\gamma(F(s)).
$

By \eqref{Eq-R-diff} and Young's inequality, 
\begin{align*}
p|Z_s|^{p-2} Z_s \cdot \bigl(R_z^\varepsilon(X_s)-R_z^\delta(Y_s)\bigr)
&\leq p|Z_s|^{p-1}\bigl|R_z^\varepsilon(X_s)-R_z^\delta(Y_s)\bigr| \\
&\leq p C_\sigma |z|^2 \bigl(|Z_s|^p+|Z_s|^{p-1}\theta_\sigma(\varepsilon,\delta)\bigr) \\
&\leq C_{p,\sigma}|z|^2\bigl(|Z_s|^p+\theta_\sigma(\varepsilon,\delta)^p\bigr),
\end{align*}
with $C_{p,\sigma}$ independent of $\varepsilon$ and $\delta$.
Taking expectations and integrating over $B$, it follows that
\begin{align}\label{Eq-correction-approx-bound}
p \int_B \mathbb{E}\bigl[|Z_s|^{p-2}Z_s\cdot\bigl(R_z^\varepsilon(X_s)-R_z^\delta(Y_s)\bigr)\bigr]\nu(\mathrm{d}z)
\leq C_{p,\sigma}\gamma(F(s))+C_{p,\sigma}\theta_\sigma(\varepsilon,\delta)^p\int_B|z|^2\nu(\mathrm{d}z).
\end{align}

By \eqref{Eq-smooth-map-diff} and the triangle inequality, we have
$$
|\Delta_{s,z}|^p
\le C_p\,e^{pL_\sigma|z|}|Z_{s}|^p
+C_p\,|z|^pe^{pL_\sigma|z|}\theta_\sigma(\varepsilon,\delta)^p .
$$
The compensation formula and $\E|Z_{s}|^p\le\gamma(F(s))$ then yield
\begin{align}\label{Eq-large-jump-approx-bound}
&\qquad\E\int_0^t\int_{\Gamma_R}\bigl[|\Delta_{s-,z}|^p-|Z_{s-}|^p\bigr]N(\ds,\dz)\nonumber\\
&\le\int_0^t\int_{\Gamma_R}\E\left[
|\varphi_z^\varepsilon(X_{s})-\varphi_z^\delta(Y_{s})|^p
\right]\nu(\dz)ds\nonumber\\
&\le C_{p,R}\int_0^t\gamma(F(s))ds
+C_{p}\,\theta_\sigma(\varepsilon,\delta)^p
\int_{\Gamma_R}|z|^pe^{pL_\sigma|z|}\nu(\dz)t.
\end{align}
On $\Gamma_R$ one has $|z|\le R$, hence $\int_{\Gamma_R}e^{pL_\sigma|z|}\nu(\dz)\le e^{pL_\sigma R}\nu(\Gamma_R)=:C_{p,R}<\infty$. 

We have now estimated all the terms in the expected It\^o identity. Combining \eqref{Eq-drift-approx-bound}--\eqref{Eq-large-jump-approx-bound} in \eqref{Eq-approx-Ito-full} gives
\begin{align}\label{Eq-lemma42-pre}
F(t)
\le C_{p,R,T}\left(|x-y|^p+\Theta_{p,R}(\varepsilon,\delta)\right)
+C_{p,R,T}\int_0^t\gamma(F(s))\ds.
\end{align}

The initial
points lie in a fixed fundamental domain, and the mollification errors
in \eqref{Eq-theta-definitions} are uniformly bounded. We may therefore
choose $\eta\in(0,1]$, independent of $\varepsilon,\delta,x,y$, such
that $\eta C_{p,R,T}\le 1$ and
\[
z_0:=\eta C_{p,R,T}\bigl(|x-y|^p+\Theta_{p,R}(\varepsilon,\delta)\bigr)
\le \exp\bigl(1-2e^{C_{p,R,T}T}\bigr).
\]
By concavity and $\gamma(0)=0$, we have
$\eta\gamma(r)\le\gamma(\eta r)$. Thus \eqref{Eq-lemma42-pre} allows
us to apply Lemma~\ref{Lem-osgood} to $\eta F$ with initial bound $z_0$. Since $z_0\le 1$, taking the supremum over $[0,t]$
gives, with $C=e/\eta\ge C_{p,R,T}$,
\[
\sup_{r\in[0,t]}F(r)
\le \frac{e}{\eta}z_0^{e^{-C_{p,R,T}t}}
\le C z_0^{e^{-Ct}}
\le C\bigl(|x-y|^p+\Theta_{p,R}(\varepsilon,\delta)\bigr)^{e^{-Ct}}.
\]
This proves \eqref{Eq-lemma42-jump}. Taking $x=y$ and then letting
$\varepsilon,\delta\downarrow0$ gives the Cauchy property.
\end{proof}

\begin{rmk}\label{Rmk-mollify-truncate-mp}
For fixed $\varepsilon$ and $R$, the spatial derivative of the
smooth flow $\psi^{\varepsilon,R}$ satisfies the variational
equation; see \cite[Section~5]{HartmannPavlyukevich2023}.
\begin{align*}
\mathrm dD\psi_t^{\varepsilon,R}(x)
={}&Du_t^\varepsilon\bigl(\psi_t^{\varepsilon,R}(x)\bigr)
D\psi_t^{\varepsilon,R}(x)\,\mathrm dt
+\sum_{i=1}^d
D\sigma_i^\varepsilon\bigl(\psi_{t-}^{\varepsilon,R}(x)\bigr)
D\psi_{t-}^{\varepsilon,R}(x)\diamond\mathrm d(L_t^R)^i.
\end{align*}
Applying the Marcus chain rule \cite[Proposition~4.2]{KPP95} to the joint process
$(\psi^{\varepsilon,R},D\psi^{\varepsilon,R})$ and using Jacobi's formula, we obtain
\begin{align*}
\mathrm d\det D\psi_t^{\varepsilon,R}(x)
={}&\operatorname{div}u_t^\varepsilon
\bigl(\psi_t^{\varepsilon,R}(x)\bigr)
\det D\psi_t^{\varepsilon,R}(x)\,\mathrm dt\\
&+\sum_{i=1}^d\operatorname{div}\sigma_i^\varepsilon
\bigl(\psi_{t-}^{\varepsilon,R}(x)\bigr)
\det D\psi_{t-}^{\varepsilon,R}(x)\diamond\mathrm d(L_t^R)^i
=0,
\end{align*}
since spatial convolution preserves the divergence-free property.
As $D\psi_0^{\varepsilon,R}(x)=I$, it follows that
\[
\det D\psi_t^{\varepsilon,R}(x)=1,\qquad t\in[0,T],
\]
almost surely for each fixed $x$. 
The change-of-variables formula therefore yields
\begin{align}\label{Eq-smooth-truncated-mp}
\int_{\Ttwo}g\bigl(\psi_t^{\varepsilon,R}(x)\bigr)\,\mathrm dx
=\int_{\Ttwo}g(x)\,\mathrm dx,
\qquad g\in C(\Ttwo),\quad t\in[0,T].
\end{align}
\end{rmk}

\begin{lem}\label{Lem-smooth-approx}
For every $x\in\Ttwo$, equation \eqref{Eq-linear-Ito} has a unique adapted strong solution $X^x$ with c\`adl\`ag trajectories. 
\end{lem}

\begin{proof}
Fix $x\in\Ttwo$ and $R>1$. By Lemma~\ref{Lem-approx-cauchy},
\[
\lim_{\varepsilon,\delta\downarrow0}
\sup_{t\le T}\E
\left|\psi_t^{\varepsilon,R}(x)
-\psi_t^{\delta,R}(x)\right|^2=0.
\]
Let $X^{R,x}$ denote the limit in
$L^2([0,T]\times\Omega)$. Since each c\`adl\`ag process
$\psi^{\varepsilon,R}(x)$ agrees with its left limits
for $(\mathrm ds\otimes\P)$-almost every $(s,\omega)$,
the predictable processes $\psi_{s-}^{\varepsilon,R}(x)$
have the same limit in this space. We therefore choose
a predictable representative of $X^{R,x}$.

We now pass to the limit in \eqref{Eq-smooth-truncated-flow}.
The boundedness and uniform spatial continuity of $u$,
together with \eqref{Eq-mollifier-errors}, give
\[
\lim_{\varepsilon\downarrow0}
\E\int_0^T
\left|
u_s^\varepsilon\bigl(\psi_s^{\varepsilon,R}(x)\bigr)
-u_s\bigl(X_s^{R,x}\bigr)
\right|^2\,\mathrm ds=0.
\]
Similarly, \eqref{Eq-R-diff} implies
\[
\lim_{\varepsilon\downarrow0}
\E\int_0^T
\left|
\int_B
\left[
R_z^\varepsilon\bigl(\psi_s^{\varepsilon,R}(x)\bigr)
-R_z\bigl(X_s^{R,x}\bigr)
\right]\nu(\mathrm dz)
\right|^2\,\mathrm ds=0.
\]
Moreover, by \eqref{Eq-H-diff} we have
\[
\lim_{\varepsilon\downarrow0}
\E\int_0^T\int_{|z|\le R}
\left|
H_z^\varepsilon\bigl(\psi_{s-}^{\varepsilon,R}(x)\bigr)
-H_z\bigl(X_s^{R,x}\bigr)
\right|^2
\nu(\mathrm dz)\,\mathrm ds=0.
\]
Thus, we obtain, for
$(\mathrm dt\otimes\P)$-almost every $(t,\omega)$,
\begin{align*}
X_t^{R,x}
={}&x+\int_0^t u_s\bigl(X_s^{R,x}\bigr)\,\mathrm ds
+\int_0^t\int_B
H_z\bigl(X_s^{R,x}\bigr)
\,\widetilde N(\mathrm ds,\mathrm dz)\\
&+\int_0^t\int_{\Gamma_R}
H_z\bigl(X_s^{R,x}\bigr)
\,N(\mathrm ds,\mathrm dz)
+\int_0^t\int_B
R_z\bigl(X_s^{R,x}\bigr)
\,\nu(\mathrm dz)\,\mathrm ds.
\end{align*}
The right-hand side defines an adapted c\`adl\`ag
representative of $X^{R,x}$, which we continue to denote
by the same symbol. The preceding convergence, together
with the Cauchy--Schwarz inequality and the Poisson
isometry, also gives
\[
\lim_{\varepsilon\downarrow0}
\sup_{t\le T}\E
\left|\psi_t^{\varepsilon,R}(x)-X_t^{R,x}\right|^2=0.
\]

We next show that the solutions corresponding to different
cutoffs agree before the first omitted jump. Set
\[
\tau_R:=\inf\{t\ge0:|\Delta L_t|>R\},
\qquad \inf\varnothing:=\infty.
\]
For integers $2\le R<R'$, the smooth equations have the
same coefficients and driving jumps on $[0,\tau_R)$.
Pathwise uniqueness for these equations gives
\[
\psi_t^{\varepsilon,R}(x)
=\psi_t^{\varepsilon,R'}(x),
\qquad t\in[0,T],\quad t<\tau_R,
\]
almost surely. Hence
\begin{align*}
&\E\left[
\mathbf1_{\{t<\tau_R\}}
|X_t^{R,x}-X_t^{R',x}|^2
\right]\\
&\quad=
\E\left[
\mathbf1_{\{t<\tau_R\}}
\left|
X_t^{R,x}-\psi_t^{\varepsilon,R}(x)
+\psi_t^{\varepsilon,R'}(x)-X_t^{R',x}
\right|^2
\right]\\
&\quad\le
2\E\left|X_t^{R,x}-\psi_t^{\varepsilon,R}(x)\right|^2
+2\E\left|\psi_t^{\varepsilon,R'}(x)-X_t^{R',x}\right|^2.
\end{align*}
Letting $\varepsilon\to 0$,
we obtain
\[
\E\left[
\mathbf1_{\{t<\tau_R\}}
|X_t^{R,x}-X_t^{R',x}|^2
\right]=0.
\]Taking a common null set for all integer cutoffs and
all rational times in $[0,T]$, together with $T$, and
then using right continuity, we obtain
\[
X_t^{R,x}=X_t^{R',x},
\qquad t\in[0,T],\quad t<\tau_R,
\]
simultaneously for all integers $2\le R<R'$.

There are almost surely only finitely many jumps larger
than one on $[0,T]$. Hence $\tau_R>T$ for all sufficiently
large $R$, and we may consistently define
\[
X_t^x=X_t^{R,x}
\quad\text{on }\{t<\tau_R\}.
\]
Then $X^x$ solves \eqref{Eq-linear-Ito} on
$[0,T]$. Pathwise uniqueness follows from
Lemma~\ref{Lem-space-time} with equal initial points.
\end{proof}

The solutions have so far been constructed for each initial point separately. To use them in the nonlinear iteration, we need a jointly measurable flow with spatially continuous maps and measure preservation. The spatial estimate in Lemma \ref{Lem-space-time} and the measure-preserving approximations provide these properties.

\begin{lem}\label{Lem-linear-flow}
Under Assumptions \ref{Ass-main}, \ref{Ass-main-0801} and \ref{Assumption 080101}, the solution of \eqref{Eq-linear-Ito} admits a jointly measurable version
$$
\psi:[0,T]\times\Ttwo\times\Omega\to\Ttwo
$$
which is a measure-preserving flow of class $C^\alpha$ in space for some $\alpha>0$ and of class c\`adl\`ag in time. 
\end{lem}

\begin{proof}
The estimate in Lemma \ref{Lem-space-time} gives spatial H\"older continuity on a sufficiently short interval. We shall first construct the flow on such intervals and then join them by pathwise uniqueness. Choose $\tau>0$ small enough such that
\begin{align}\label{Eq-holder-time-step}
p_H e^{-2L_u\tau}>2,
\end{align}
and choose a subdivision
$$
0=t_0<t_1<\cdots<t_N=T,
\qquad t_{k+1}-t_k\le\tau,
$$
where $N=\lceil T/\tau\rceil$. Denote by $\Psi_{k,t}(a)$ the solution on $[t_k,t_{k+1}]$ started from $a\in\Ttwo$ at time $t_k$. Applying the Kolmogorov criterion on each short interval $[t_k,t_{k+1}]$, we obtain that $\Psi_{k,t}(a)$ is $\alpha_0$ H\"older continuous in space, i.e. for each 
$$
0<\alpha_0<e^{-2L_u\tau}-\frac{2}{p_H},
$$ 
there is an almost surely finite $C_T(\omega)$ such that
$$
\sup_{t\in[t_k,t_{k+1}]}|\Psi_{k,t}(x,\omega)-\Psi_{k,t}(y,\omega)|
\le C_T(\omega)|x-y|^{\alpha_0},
\qquad x,y\in\Ttwo.
$$
Pathwise uniqueness in Lemma \ref{Lem-smooth-approx} allows these versions to be joined through
$$
\psi_t(x)=\Psi_{k,t}\bigl(\psi_{t_k}(x)\bigr),
\qquad t\in[t_k,t_{k+1}].
$$
Composing the H\"older estimates over the finitely many intervals, we obtain, outside one null set,
\begin{align}\label{Eq-global-spatial-holder}
\sup_{t\in[0,T]}|\psi_t(x,\omega)-\psi_t(y,\omega)|
\le C_T(\omega)|x-y|^{\alpha},
\qquad x,y\in\Ttwo,
\end{align}
where $\alpha=\alpha_0^N$.

It remains to prove that the flow preserves Lebesgue measure. We pass this property from the smooth approximations to the limit, using Remark \ref{Rmk-mollify-truncate-mp}:
\begin{align}\label{Eq-smooth-mp}
\int_{\Ttwo}g(\psi_t^{\varepsilon,R}(x,\omega))\dx
=\int_{\Ttwo}g(x)\dx.
\end{align}
Testing this identity against bounded measurable functions $F: \Omega\to\mathbb R$ and $h:[0,T]\to\mathbb R$, we obtain, for every continuous bounded function $g: \Ttwo\to \mathbb{R}$,
\begin{align}\label{Eq-arma-test-approx}
\int_0^T h(t)\E\left[
F\int_{\Ttwo}g(\psi_t^{\varepsilon,R}(x))\dx
\right]\dt
=\int_0^T h(t)\E[F]
\left(\int_{\Ttwo}g(x)\dx\right)\dt.
\end{align}

By Lemma \ref{Lem-smooth-approx}, we choose a diagonal sequence $\varepsilon_n\downarrow0$, $R_n\uparrow\infty$ such that
$$
\psi_t^{\varepsilon_n,R_n}(x,\omega)
\longrightarrow\psi_t(x,\omega)
$$
for almost every $(t,x,\omega)$. Since $F$, $h$ and $g$ are bounded, dominated convergence in \eqref{Eq-arma-test-approx} yields
\begin{align}\label{Eq-arma-test-limit}
&\int_0^T h(t)\E\left[
F\int_{\Ttwo}g(\psi_t(x))\dx
\right]\dt
=\int_0^T h(t)\E[F]
\left(\int_{\Ttwo}g(x)\dx\right)\dt.
\end{align}
Since finite linear combinations of $h(t)F(\omega)$ are dense in $L^1([0,T]\times\Omega,\,\dt\otimes\P)$,
\begin{align}\label{Eq-ae-time-mp}
\int_{\Ttwo}g(\psi_t(x,\omega))\dx
=\int_{\Ttwo}g(x)\dx
\end{align}
for almost every $(t,\omega)$. By the separability of $C(\Ttwo)$, there is a $(\dt\otimes\P)$-null set $\mathcal N\subset[0,T]\times\Omega$ such that, for every $(t,\omega)\notin\mathcal N$,
\begin{align}\label{Eq-mp-off-N}
\int_{\Ttwo}g(\psi_t(x,\omega))\dx=\int_{\Ttwo}g(x)\dx
\qquad\text{for all }g\in C(\Ttwo).
\end{align}

By Fubini's theorem, for Lebesgue-almost every $t\in[0,T]$ the section
\[
\mathcal N_t:=\{\omega\in\Omega:(t,\omega)\in\mathcal N\}
\]
is $\P$-null. Set
\[
D:=\{t\in[0,T]:\P(\mathcal N_t)=0\},
\]
then $D$ is dense in $[0,T]$. Choose a countable
dense subset $D_0=\{t_i\}_{i\in\mathbb N}\subset D$ and define
\[
\mathcal N_0:=\bigcup_{i\in\mathbb N}\mathcal N_{t_i}.
\]
Since each $\mathcal N_{t_i}$ is $\P$-null, $\mathcal N_0$ is $\P$-null. Therefore,
for every $\omega\notin\mathcal N_0$, every $t_i\in D_0$, and every
$g\in C(\Ttwo)$,
\[
\int_{\Ttwo}g(\psi_{t_i}(x,\omega))\dx=\int_{\Ttwo}g(x)\dx.
\]

Fix $\omega\notin\mathcal N_0$ and $g\in C(\Ttwo)$. Since
$t\mapsto\psi_t(x,\omega)$ is c\`adl\`ag and $g$ is bounded and continuous, we have
\[
t\longmapsto\int_{\Ttwo}g(\psi_t(x,\omega))\dx
\]
is right-continuous. Hence, for every $t\in[0,T)$, we may choose a sequence
$t_{i_n}\in D_0$ such that $t_{i_n}\downarrow t$, and obtain
\[
\int_{\Ttwo}g(\psi_t(x,\omega))\dx
=\lim_{n\to\infty}\int_{\Ttwo}g(\psi_{t_{i_n}}(x,\omega))\dx
=\int_{\Ttwo}g(x)\dx.
\]
Thus, outside one $\P$-null set, $\psi_t(\cdot,\omega)$ preserves Lebesgue measure
for every $t\in[0,T]$.
\end{proof}

\subsection{The nonlinear fixed point}

We return to the nonlinear equation \eqref{Eq-Flow}, still under Assumption \ref{Ass-main-0801}. The linear construction associates a flow with each prescribed velocity $u^\psi$; a solution of \eqref{Eq-Flow} is obtained when this flow agrees with $\psi$. Following \cite{BFM-16}, we seek such a fixed point by iteration in a complete space that retains measure preservation.

Identify $\Ttwo$ with $Q=[0,1)^2$, and represent the iterates by $\mathbb R^2$-valued maps on $Q$, with projection $\bar\psi$ to the torus. Denoting the progressive $\sigma$-algebra by $\mathrm{Prog}$, set
\[
SM_T=\left\{\psi:[0,T]\times Q\times\Omega\to\mathbb R^2:
\begin{array}{l}
\psi\text{ is }\mathrm{Prog}\otimes\mathcal B(Q)\text{-measurable},\\
\displaystyle\operatorname*{ess\,sup}_{t\le T}\int_Q\E|\psi_t(x)|\,\mathrm dx<\infty,\\
\bar\psi_t\text{ preserves Lebesgue measure for }(\mathrm dt\otimes\P)\text{-a.e. }(t,\omega)
\end{array}\right\}.
\]
Endowed with the distance
\begin{align}\label{Eq-SM-distance}
d_T(\psi^1,\psi^2)
=\operatorname*{ess\,sup}_{t\le T}\int_Q\E|\psi_t^1(x)-\psi_t^2(x)|\,\mathrm dx.
\end{align}
The space $SM_T$ is complete. 


For $\psi\in SM_T$, define $u^\psi$ by \eqref{Eq-u-psi} and write $L_{0,K}:=\|K\|_{L^1(\Ttwo)}$. The kernel bounds in \cite[Lemma 2.17]{BFM-16} and measure preservation give
\[
\|u_t^\psi\|_\infty\le L_{0,K}\|\xi_0\|_\infty,
\qquad
|u_t^\psi(x)-u_t^\psi(y)|\le L_K\|\xi_0\|_\infty\gamma(|x-y|)
\]
for a.e. $(t,\omega)$. Setting $u^\psi=0$ on the exceptional progressive null set, we obtain a drift satisfying Assumption \ref{Assumption 080101}.

Recall that $\mathcal G(\psi):=X^{u^\psi}$ denotes the solution flow
of \eqref{Eq-linear} with drift $u^\psi$.
By Lemma~\ref{Lem-linear-flow}, $\mathcal G(\psi)\in SM_T$
for every $\psi\in SM_T$. Thus $\mathcal G$ defines a map
\[
\mathcal G:SM_T\longrightarrow SM_T.
\]
A fixed point $\Phi=\mathcal G(\Phi)$ is exactly a solution of \eqref{Eq-Flow}. To control the iteration, we estimate how $\mathcal G(\psi)$ changes with $\psi$. We collect the contribution of the jump terms in the constant
\begin{align}\label{Eq-Jsigma}
\mathfrak J_\sigma:=C_{1,\sigma}\int_B|z|^2\nu(\mathrm dz)
+\int_{B^c}\bigl(e^{L_\sigma|z|}-1\bigr)\nu(\mathrm dz)<\infty,
\end{align}
where $C_{1,\sigma}$ absorbs the constants in the two small-jump terms.

\begin{lem}\label{Lem-Picard}
Let $\psi^1,\psi^2\in SM_T$. Then, for every $t\in[0,T]$,
\begin{align}\label{Eq-Picard-1}
\int_{\Ttwo}\E\bigl|\mathcal G(\psi^1)_t(x)-\mathcal G(\psi^2)_t(x)\bigr|\dx
\le\ & L_K\|\xi_0\|_{L^\infty}\int_0^t\gamma\!\left(\int_{\Ttwo}\E|\psi_s^1(x)-\psi_s^2(x)|\dx\right)\ds\nonumber\\
&+L_K\|\xi_0\|_{L^\infty}\int_0^t\gamma\!\left(\int_{\Ttwo}\E|\mathcal G(\psi^1)_s(x)-\mathcal G(\psi^2)_s(x)|\dx\right)\ds\nonumber\\
&+\mathfrak J_\sigma\int_0^t\int_{\Ttwo}\E|\mathcal G(\psi^1)_s(x)-\mathcal G(\psi^2)_s(x)|\dx\,\ds .
\end{align}
Consequently, for every $\varepsilon\in(0,1/e)$,
\begin{align}\label{Eq-Picard-2}
\int_{\Ttwo}\E\bigl|\mathcal G(\psi^1)_t(x)-\mathcal G(\psi^2)_t(x)\bigr|\dx
\le\ & \bigl(L_K\|\xi_0\|_{L^\infty}+\mathfrak J_\sigma\bigr)(-\log\varepsilon)\int_0^t\int_{\Ttwo}\E|\mathcal G(\psi^1)_s(x)-\mathcal G(\psi^2)_s(x)|\dx\,\ds\nonumber\\
&+L_K\|\xi_0\|_{L^\infty}(-\log\varepsilon)\int_0^t\int_{\Ttwo}\E|\psi_s^1(x)-\psi_s^2(x)|\dx\,\ds\nonumber\\
&+2L_K\|\xi_0\|_{L^\infty}\,t\varepsilon .
\end{align}
\end{lem}

\begin{proof}
Write $X_t^j(x)=\mathcal G(\psi^j)_t(x)$, $j=1,2$, and $Z_t(x)=X_t^1(x)-X_t^2(x)$. We first fix $x$ and omit it from the notation. To estimate $|Z_t|$, we apply It\^o's formula to
\[
f_\delta(w)=(|w|^2+\delta)^{1/2},\qquad\delta>0.
\]
The function $f_\delta$ is convex and $1$-Lipschitz. Moreover,
\begin{align}\label{Eq-fdelta-bregman}
0\le f_\delta(a+b)-f_\delta(a)-\nabla f_\delta(a)\cdot b
\le\frac{|b|^2}{f_\delta(a)}\le\frac{|b|^2}{|a|},
\qquad a\neq0.
\end{align}

Recall that $H_z=\varphi_z-\mathrm{id}$ and $R_z=H_z-\sum_{i=1}^dz_i\sigma_i$.  Applying It\^o's formula and taking expectations, we have
\begin{align*}
\E f_\delta(Z_t)-\sqrt\delta
={}&\E\int_0^t\nabla f_\delta(Z_s)\cdot
\bigl(u_s^{\psi^1}(X_s^1)-u_s^{\psi^2}(X_s^2)\bigr)\ds\\
&+\E\int_0^t\int_B\Bigl[
f_\delta\bigl(\varphi_z(X^1_{s-})-\varphi_z(X^2_{s-})\bigr)-f_\delta(Z_{s-})\\
&\hspace{5em}-\nabla f_\delta(Z_{s-})\cdot
\bigl(H_z(X^1_{s-})-H_z(X^2_{s-})\bigr)\Bigr]\nu(\dz)\ds\\
&+\E\int_0^t\int_{B^c}\Bigl[
f_\delta\bigl(\varphi_z(X^1_{s-})-\varphi_z(X^2_{s-})\bigr)-f_\delta(Z_{s-})\Bigr]\nu(\dz)\ds\\
&+\E\int_0^t\int_B\nabla f_\delta(Z_s)\cdot
\bigl(R_z(X_s^1)-R_z(X_s^2)\bigr)\nu(\dz)\ds\\
:={}& I_1+I_2+I_3+I_4.
\end{align*}
For $z\in B$, we have by \eqref{Eq-varphiIncr}
\[
|H_z(X^1_{s-})-H_z(X^2_{s-})|
\le(e^{L_\sigma|z|}-1)|Z_{s-}|
\le C_\sigma|z|\,|Z_{s-}|.
\]
By \eqref{Eq-fdelta-bregman}, we further obtain
\begin{align*}
0\le{}&f_\delta\bigl(\varphi_z(X^1_{s-})-\varphi_z(X^2_{s-})\bigr)-f_\delta(Z_{s-})
-\nabla f_\delta(Z_{s-})\cdot
\bigl(H_z(X^1_{s-})-H_z(X^2_{s-})\bigr)
\le C_\sigma|z|^2|Z_{s-}|.
\end{align*}

Using \eqref{Eq-RzLip} along with the fact that $|\nabla f_\delta|\le1$, 
\[
\bigl|\nabla f_\delta(Z_s)\cdot
\bigl(R_z(X_s^1)-R_z(X_s^2)\bigr)\bigr|
\le C_\sigma|z|^2|Z_s|.
\]
The Lipschitz property of $f_\delta$ and \eqref{Eq-varphiIncr} yield directly
\begin{align*}
&\left|f_\delta\bigl(\varphi_z(X^1_{s-})-\varphi_z(X^2_{s-})\bigr)-f_\delta(Z_{s-})\right|
\le |H_z(X^1_{s-})-H_z(X^2_{s-})|
\le(e^{L_\sigma|z|}-1)|Z_{s-}|.
\end{align*}
Thus, after integration in $x$, we have
\[
 I_2+I_3+I_4\le \mathfrak J_\sigma\int_0^t\int_{\Ttwo}\E|Z_s(x)|\dx\,\ds,
\]
uniformly in $\delta$. 

It remains to estimate $I_1$. Note that 
\begin{align*}
u_s^{\psi^1}(X_s^1)-u_s^{\psi^2}(X_s^2)
=u_s^{\psi^1}(X_s^1)-u_s^{\psi^1}(X_s^2)
+u_s^{\psi^1}(X_s^2)-u_s^{\psi^2}(X_s^2).
\end{align*}
The common log-Lipschitz bound and concavity of $\gamma$ give
\begin{align*}
\int_{\Ttwo}\E\bigl|u_s^{\psi^1}(X_s^1(x))-u_s^{\psi^1}(X_s^2(x))\bigr|\dx
&\le L_K\|\xi_0\|_{L^\infty}\int_{\Ttwo}\E\gamma(|Z_s(x)|)\dx\\
&\le L_K\|\xi_0\|_{L^\infty}\gamma\!\left(\int_{\Ttwo}\E|Z_s(x)|\dx\right).
\end{align*}
Using \eqref{Eq-logLip}, \eqref{Eq-u-psi} and measure preservation of $X_s^2$, we have
\begin{align*}
&\int_{\Ttwo}\bigl|u_s^{\psi^1}(X_s^2(x))-u_s^{\psi^2}(X_s^2(x))\bigr|\dx\\
&\quad\le\|\xi_0\|_{L^\infty}\int_{\Ttwo}\int_{\Ttwo}
\bigl|K(X_s^2(x)-\psi_s^1(y))-K(X_s^2(x)-\psi_s^2(y))\bigr|\dx\,\dy\\
&\quad=\|\xi_0\|_{L^\infty}\int_{\Ttwo}\int_{\Ttwo}
\bigl|K(x-\psi_s^1(y))-K(x-\psi_s^2(y))\bigr|\dx\,\dy\\
&\quad\le L_K\|\xi_0\|_{L^\infty}\int_{\Ttwo}\gamma(|\psi_s^1(y)-\psi_s^2(y)|)\dy.
\end{align*}
Taking expectations and applying Jensen's inequality once more, we obtain
\[
\int_{\Ttwo}\E\bigl|u_s^{\psi^1}(X_s^2(x))-u_s^{\psi^2}(X_s^2(x))\bigr|\dx
\le L_K\|\xi_0\|_{L^\infty}\gamma\!\left(\int_{\Ttwo}\E|\psi_s^1(y)-\psi_s^2(y)|\dy\right).
\]

We may now integrate the expected It\^o identity in $x$ and let $\delta\downarrow0$. The preceding bounds are integrable and independent of $\delta$. Thus, we obtain 
\begin{align*}
\int_{\Ttwo}\E|Z_t(x)|\dx
\le{}&L_K\|\xi_0\|_{L^\infty}\int_0^t\gamma\!\left(\int_{\Ttwo}\E|\psi_s^1(x)-\psi_s^2(x)|\dx\right)\ds\\
&+L_K\|\xi_0\|_{L^\infty}\int_0^t\gamma\!\left(\int_{\Ttwo}\E|Z_s(x)|\dx\right)\ds
+\mathfrak J_\sigma\int_0^t\int_{\Ttwo}\E|Z_s(x)|\dx\,\ds.
\end{align*}
This is \eqref{Eq-Picard-1}. Finally, applying
\[
\gamma(r)\le-r\log\varepsilon+\varepsilon,
\qquad 0<\varepsilon<1/e,
\]
to the two $\gamma$-terms and using $-\log\varepsilon\ge1$ in the last term gives \eqref{Eq-Picard-2}.
\end{proof}

\begin{thm}\label{Thm-flow-moment}
Under Assumptions \ref{Ass-main} and \ref{Ass-main-0801}, equation \eqref{Eq-Flow} has a unique solution in $SM_T$ for every $T>0$, which is a measure-preserving stochastic  flow of class $C^\alpha$ in space and c\`adl\`ag in time.
\end{thm}

\begin{proof}
Fix a time $T_0>0$ to be chosen below, and define the Picard sequence in $SM_{T_0}$ by
$$
\Phi^0_t(x)=x,\qquad \Phi^{n+1}=\mathcal G(\Phi^n),\quad n\ge0 .
$$
Since $\Phi^0\in SM_{T_0}$ and $\mathcal G$ maps $SM_{T_0}$ into itself, all iterates $\Phi^n$ belong to $SM_{T_0}$. Put
$$
\rho^n_t:=\sup_{k\ge n}\int_{\Ttwo}\E|\Phi^{k+1}_t(x)-\Phi^k_t(x)|\dx .
$$
The sequence $\rho^n_t$ is decreasing in $n$ and $\sup_{t\le T_0}\rho_t^0<\infty$.

By \eqref{Eq-Picard-2}, we have for $\varepsilon\in(0,1/e)$, 
\begin{align*}
\int_{\Ttwo}\E|\Phi^{k+1}_t-\Phi^k_t|\dx
\le\ &(L_K\|\xi_0\|_{L^\infty}+\mathfrak J_\sigma)(-\log\varepsilon)\int_0^t\int_{\Ttwo}\E|\Phi^{k+1}_s-\Phi^k_s|\dx\,\ds\\
&+L_K\|\xi_0\|_{L^\infty}(-\log\varepsilon)\int_0^t\int_{\Ttwo}\E|\Phi^k_s-\Phi^{k-1}_s|\dx\,\ds
+2L_K\|\xi_0\|_{L^\infty}\,t\varepsilon .
\end{align*}
Taking the supremum over $k\ge n$ and using $\rho^n_s\le\rho^{n-1}_s$, we obtain for $n\ge1$, 
$$
\rho^n_t\le C_0(-\log\varepsilon)\int_0^t\rho^{n-1}_s\ds+2L_K\|\xi_0\|_{L^\infty}\,t\varepsilon,
\qquad C_0:=2L_K\|\xi_0\|_{L^\infty}+\mathfrak J_\sigma.
$$
By \cite[Lemma~A.1, (A.3)]{BFM-16}, we obtain
\begin{align}\label{rho_equ}
\rho^n_t\le\frac{(e\,C_0\,t)^n}{\sqrt{2\pi n}}\ \sup_{s\in[0,t]}\rho^0_s
+2L_K\|\xi_0\|_{L^\infty}\,t\,\bigl(e^{C_0t-1}\bigr)^n,
\qquad t\in[0,T_0].
\end{align}
Choose $T_0>0$ so that
$$
e\,C_0\,T_0=e\,(2L_K\|\xi_0\|_{L^\infty}+\mathfrak J_\sigma)\,T_0<1,
$$
from which we have
$$
\sum_{n=0}^\infty\ \sup_{t\in[0,T_0]}\rho^n_t<\infty .
$$
In particular, there exists a unique $\Phi\in SM_{T_0}$ such that the Cauchy sequence $(\Phi^n)_n$ converges in $SM_{T_0}$ to $\Phi$. To identify it as a fixed point, we use the continuity of $\mathcal G$, which follows from \eqref{Eq-Picard-1}. Indeed, suppose that $d_{T_0}(\psi^n,\psi)\to0$ and set
\[
w_t^n:=\int_{\Ttwo}\E|\mathcal G(\psi^n)_t-\mathcal G(\psi)_t|\dx.
\]
Using \eqref{Eq-Picard-1} along with $r\le\gamma(r)$,
\[
w_t^n\le L_K\|\xi_0\|_\infty T_0\gamma\bigl(d_{T_0}(\psi^n,\psi)\bigr)+C\int_0^t\gamma(w_s^n)\,\mathrm ds.
\]
By Lemma \ref{Lem-osgood}, we have $\sup_{t\le T_0}w_t^n\to0$. Thus, We can pass to the limit in $\Phi^{n+1}=\mathcal G(\Phi^n)$ and conclude that $\Phi=\mathcal G(\Phi)$ in $SM_{T_0}$, that is, $\Phi$ solves the linear equation \eqref{Eq-linear-Ito} with drift $u^\Phi$, which is precisely the nonlinear equation \eqref{Eq-Flow} on $[0,T_0]$.

For uniqueness, let $\Phi,\Psi\in SM_{T_0}$ be two solutions and set
$$
w_t:=\int_{\Ttwo}\E|\Phi_t(x)-\Psi_t(x)|\dx .
$$
Since both flows are fixed points of $\mathcal G$, by \eqref{Eq-Picard-1}, we have
$$
w_t\le 2L_K\|\xi_0\|_{L^\infty}\int_0^t\gamma(w_s)\ds+\mathfrak J_\sigma\int_0^tw_s\ds
\le(2L_K\|\xi_0\|_{L^\infty}+\mathfrak J_\sigma)\int_0^t\gamma(w_s)\ds ,
$$
where we used $r\le\gamma(r)$. Applying Lemma \ref{Lem-osgood} again, we obtain $\Phi=\Psi$.

Now we extend the solution, define on $[0,2T_0]$
\[
\widehat\Phi_t^0=\Phi_{t\wedge T_0},
\qquad
\widehat\Phi^{n+1}=\mathcal G_{2T_0}(\widehat\Phi^n).
\]
By pathwise uniqueness for the linear equation, all iterates agree
with $\Phi$ on $[0,T_0]$. On $[T_0,2T_0]$, estimates
\eqref{Eq-Picard-1}--\eqref{Eq-Picard-2} hold with the time integrals
starting at $T_0$ and the same constants. The preceding convergence
and uniqueness arguments therefore give a unique extension to
$[0,2T_0]$. Repeating this construction yields a unique solution
on $[0,T]$.

Finally, the stated measure-preserving property and spatial H\"older regularity are inherited from the linear flow of Lemma \ref{Lem-linear-flow}, applied on each subinterval of a subdivision of $[0,T]$ satisfying \eqref{Eq-holder-time-step}.
\end{proof}

\subsection{Proof of Theorem \ref{Thm-flow}}\label{Sec-proof-flow}

The preceding theorem constructs the nonlinear flow under Assumption \ref{Ass-main-0801}. In this subsection we prove Theorem \ref{Thm-flow} for a general L\'evy measure without additional assumptions. For $R>1$, write
\[
\nu_R(\mathrm dz)=\mathbf1_{\{|z|\le R\}}\nu(\mathrm dz),\qquad
L_t^R=\int_0^t\int_Bz\,\widetilde N(\mathrm ds,\mathrm dz)
+\int_0^t\int_{1<|z|\le R}z\,N(\mathrm ds,\mathrm dz),
\]
and $L^\infty=L$. For every $p\ge2$,
\[
\int_{B^c}e^{pL_\sigma|z|}\nu_R(\mathrm dz)
\le e^{pL_\sigma R}\nu(B^c)<\infty.
\]
Thus Assumption \ref{Ass-main-0801} holds for every choice of $p_H>2$, and the preceding results apply to every fixed cutoff. Define $\tau_R=\inf\{t\ge0:|\Delta L_t|>R\}$, with $\inf\varnothing=\infty$. Then, for every $T>0$,
\begin{align}\label{Eq-cutoff-exhaustion}
\P(\tau_R\le T)=1-e^{-T\nu(|z|>R)}
\le T\nu(|z|>R)\rightarrow0,
\quad R\to\infty.
\end{align}

\begin{lem}\label{Lem-stopped-comparison}
Let $R>1$ and $R_1,R_2\in[R,\infty]$. For $i=1,2$, let $X^i$ be a measure-preserving c\`adl\`ag flow solving \eqref{Eq-Flow} with initial vorticity $\xi_0$ and driving process $L^{R_i}$. Then, outside one null set,
\[
X_t^1(x)=X_t^2(x),\qquad t\in[0,T],\quad t<\tau_R,\quad x\in\Ttwo.
\]
The same conclusion holds for two measure-preserving c\`adl\`ag flows solving \eqref{Eq-linear}, with driving processes $L^{R_1},L^{R_2}$ and the drift $u$ satisfying Assumption \ref{Assumption 080101}.
\end{lem}

\begin{proof}
We compare the flows on this interval by holding them fixed at their left limits at $\tau_R$, so that the jump at $\tau_R$ does not enter the estimates. Set
\[
\widehat X_t^i(x)=
\begin{cases}
X_t^i(x),&t<\tau_R,\\
X_{\tau_R-}^i(x),&t\ge\tau_R,
\end{cases}
\qquad
w_R(t)=\E\int_Q|\widehat X_t^1(x)-\widehat X_t^2(x)|\,\mathrm dx.
\]
Our aim is to prove that for every $t\in[0,T]$,
$$w_R(t)=0.$$
By definition, we have
\begin{align}\label{Eq-frozen-flow}
\widehat X_t^i(x)
={}&x+\int_0^t\mathbf1_{\{s\le\tau_R\}}
u_s^{X^i}(\widehat X_s^i(x))\,\mathrm ds+\int_0^t\int_B\mathbf1_{\{s\le\tau_R\}}
H_z(\widehat X_{s-}^i(x))\,\widetilde N(\mathrm ds,\mathrm dz)\nonumber\\
&+\int_0^t\int_{1<|z|\le R}\mathbf1_{\{s\le\tau_R\}}
H_z(\widehat X_{s-}^i(x))\,N(\mathrm ds,\mathrm dz)
+\int_0^t\mathbf1_{\{s\le\tau_R\}}\int_B
R_z(\widehat X_s^i(x))\,\nu(\mathrm dz)\,\mathrm ds.
\end{align}
For each $x\in Q$, the Poisson isometry and the
Cauchy--Schwarz inequality give
\begin{align*}
&\E\left|
\int_0^t\int_B\mathbf1_{\{s\le\tau_R\}}
H_z(\widehat X_{s-}^i(x))\,\widetilde N(\mathrm ds,\mathrm dz)
\right|\\
&\quad\le
\left(
\E\int_0^t\int_B\mathbf1_{\{s\le\tau_R\}}
|H_z(\widehat X_{s-}^i(x))|^2\,\nu(\mathrm dz)\,\mathrm ds
\right)^{1/2}\\
&\quad\le L_\sigma
\left(T\int_B|z|^2\,\nu(\mathrm dz)\right)^{1/2}.
\end{align*}
Using \eqref{Eq-jump-displacement}, \eqref{Eq-RzSup}
and the velocity bound
$\|u_s^{X^i}\|_\infty\le L_{0,K}\|\xi_0\|_{L^\infty}$
in \eqref{Eq-frozen-flow}, we obtain that
\begin{align*}
\E\int_Q|\widehat X_t^i(x)|\,\mathrm dx
\le{}&
\int_Q|x|\,\mathrm dx
+T L_{0,K}\|\xi_0\|_{L^\infty}\\
&+L_\sigma\left(T\int_B|z|^2\,\nu(\mathrm dz)\right)^{1/2}
+T L_\sigma\int_{1<|z|\le R}|z|\,\nu(\mathrm dz)\\
&+T C_\sigma\int_B|z|^2\,\nu(\mathrm dz)
\le C_{R,T},
\qquad t\in[0,T].
\end{align*}
Consequently, we have
\[
w_R(t)
\le\sum_{i=1}^2\E\int_Q|\widehat X_t^i(x)|\,\mathrm dx
\le 2C_{R,T},
\qquad t\in[0,T].
\]
When $s<\tau_R$, we have $\widehat X_s^i=X_s^i$. By \eqref{Eq-logLip} and the measure preservation of $X_s^2$, we obtain
\begin{align*}
&\int_Q
\left|u_s^{X^1}(X_s^1(x))-u_s^{X^2}(X_s^2(x))\right|
\,\mathrm dx\\
&\quad\le
\int_Q
\left|u_s^{X^1}(X_s^1(x))-u_s^{X^1}(X_s^2(x))\right|
\,\mathrm dx+
\int_Q
\left|u_s^{X^1}(X_s^2(x))-u_s^{X^2}(X_s^2(x))\right|
\,\mathrm dx\\
&\quad\le
L_K\|\xi_0\|_\infty
\int_Q\gamma\bigl(|X_s^1(x)-X_s^2(x)|\bigr)\,\mathrm dx+
\|\xi_0\|_\infty\int_Q\int_Q
\left|
K(X_s^2(x)-X_s^1(y))-K(X_s^2(x)-X_s^2(y))
\right|\,\mathrm dx\,\mathrm dy\\
&\quad=
L_K\|\xi_0\|_\infty
\int_Q\gamma\bigl(|X_s^1(x)-X_s^2(x)|\bigr)\,\mathrm dx+
\|\xi_0\|_\infty\int_Q\int_{\Ttwo}
\left|K(a-X_s^1(y))-K(a-X_s^2(y))\right|
\,\mathrm da\,\mathrm dy\\
&\quad\le
2L_K\|\xi_0\|_\infty
\int_Q\gamma\bigl(|X_s^1(x)-X_s^2(x)|\bigr)\,\mathrm dx.
\end{align*}
Similar as in the proof of Lemma~\ref{Lem-Picard}, we apply It\^o's formula to $f_\delta(\widehat X^1-\widehat X^2)$, take expectations and integrate in space and letting
$\delta\downarrow0$, we obtain
\begin{align}\label{Eq-stopped-osgood}
w_R(t)
\le{}&2L_K\|\xi_0\|_\infty
\int_0^t\gamma(w_R(s))\,\mathrm ds
+\mathfrak J_{\sigma,R}\int_0^t w_R(s)\,\mathrm ds,
\end{align}
where
\(
\mathfrak J_{\sigma,R}
=C_{1,\sigma}\int_B|z|^2\,\nu(\mathrm dz)
+\int_{1<|z|\le R}
\bigl(e^{L_\sigma|z|}-1\bigr)\,\nu(\mathrm dz)<\infty.
\)
Since $w_R$ is bounded and $r\le\gamma(r)$,
Lemma~\ref{Lem-osgood}, applied with zero initial bound,
gives $w_R(t)=0$ for every $t\in[0,T]$.

Following the argument in the proof of Lemma~\ref{Lem-linear-flow}, we deduce from spatial continuity and right continuity in time that, except on a null set, 
\[
X_t^1(x)=X_t^2(x),
\qquad x\in\Ttwo,\quad t\in[0,T],\quad t<\tau_R.
\]
\end{proof}

We first apply this comparison to the linear equation. The construction also gives a deterministic spatial H\"older exponent independent of the cutoff, which will be used for the nonlinear flow in Theorem \ref{Thm-flow}.

\begin{prop}\label{Prop-linear-general}
Under Assumption \ref{Ass-main}, \eqref{Ass-Levy}, and Assumption \ref{Assumption 080101}, the linear equation \eqref{Eq-linear} has a unique measure-preserving c\`adl\`ag flow. For every finite $T$ and every deterministic $0<\alpha_T<e^{-2L_uT}$, this flow is spatially $\alpha_T$-H\"older continuous, uniformly in $t\in[0,T]$, with an almost surely finite random constant.
\end{prop}

\begin{proof}
Fix $T>0$. For each integer $R\ge2$, let $X^R$ be the flow
supplied by Lemma~\ref{Lem-linear-flow} for the driver $L^R$.
By Lemma~\ref{Lem-stopped-comparison},
\begin{align}\label{Eq-linear-cutoff-consistency}
X_t^{R'}(x)=X_t^R(x),
\qquad t\in[0,T],\quad t<\tau_R,\quad x\in\Ttwo,
\quad R'\ge R\ge2.
\end{align}
Since we use only integer cutoffs, these identities and the
flow properties of every $X^R$ hold on a common event of
probability one. By \eqref{Eq-cutoff-exhaustion} and the
monotonicity of $\tau_R$, we may also require that $\tau_R>T$
for all sufficiently large $R$ on this event.

Following the pasting construction in the proof of
Lemma~\ref{Lem-smooth-approx}, set $\tau_1=0$ and define
\begin{align}\label{Eq-adapted-pasting}
X_t(x)=X_t^R(x)
\quad\text{on }\{\tau_{R-1}\le t<\tau_R\},
\qquad R=2,3,\ldots.
\end{align}
On the exceptional null set, put $X_t(x)=x$.
The indicators in \eqref{Eq-adapted-pasting} are progressively
measurable, so this countable construction gives a jointly
measurable, adapted process.

For almost every $\omega$, the integer
\[
R_T(\omega):=\min\{R\ge2:\tau_R(\omega)>T\}
\]
is finite. Consistency gives
\begin{align}\label{Eq-pathwise-cutoff-identity}
X_t(x,\omega)=X_t^{R_T(\omega)}(x,\omega),
\qquad (t,x)\in[0,T]\times\Ttwo.
\end{align}
Thus $X$ has c\`adl\`ag trajectories and continuous spatial
maps. Moreover, for every $g\in C(\Ttwo)$ and $t\in[0,T]$,
\[
\int_{\Ttwo}g\bigl(X_t(x,\omega)\bigr)\,\mathrm dx
=\int_{\Ttwo}g\bigl(X_t^{R_T(\omega)}(x,\omega)\bigr)
\,\mathrm dx
=\int_{\Ttwo}g(x)\,\mathrm dx.
\]
Hence the flow preserves Lebesgue measure on the same event.
The uniform spatial continuity in
\eqref{Eq-global-spatial-holder} also gives continuity of
$x\mapsto X_{t}(x)$.

The verification of \eqref{Eq-linear-Ito} for each fixed
initial point follows the same argument as in
Lemma~\ref{Lem-smooth-approx}.
Finally, Lemma~\ref{Lem-stopped-comparison} identifies any
two such flows on every $[0,\tau_R)$. It follows that the
flow is unique on $[0,T]$.

Now we prove its H\"older regularity.
Fix $0<\alpha_T<e^{-2L_uT}$. Since $L^R$ has bounded jumps,
Assumption~\ref{Ass-main-0801} holds for every finite moment
exponent. We may therefore choose $p\ge2$, independently
of $R$, such that
\[
\alpha_T<e^{-2L_uT}-\frac{2}{p}.
\]
By Lemma~\ref{Lem-space-time},
\begin{align}\label{Eq-refined-spatial-moment}
\E\sup_{t\le T}|X_t^R(x)-X_t^R(y)|^p
\le C_{p,R,T}|x-y|^{p e^{-2L_uT}},
\qquad x,y\in\Ttwo.
\end{align}
With this choice of $p$, the spatial Kolmogorov argument
in the proof of Lemma~\ref{Lem-linear-flow} applies on
the whole interval $[0,T]$. Applied in local coordinates
on $\Ttwo$, with the time supremum retained in the
increment estimate, it gives
\begin{align}\label{Eq-cutoff-holder}
\sup_{t\le T}|X_t^R(x)-X_t^R(y)|
\le C_{R,T}(\omega)|x-y|^{\alpha_T},
\qquad x,y\in\Ttwo,
\end{align}
where $C_{R,T}<\infty$ almost surely.
Spatial continuity ensures that this estimate holds
for the versions $X^R$ already chosen.

The exponent $\alpha_T$ is the same for every cutoff.
Taking a countable intersection over integers $R\ge2$,
we may assume that \eqref{Eq-cutoff-holder} holds for
all these cutoffs on the event used in the first part.
By \eqref{Eq-pathwise-cutoff-identity}, the same estimate
holds for $X$, with
\[
C_T(\omega)=C_{R_T(\omega),T}(\omega)<\infty
\qquad\text{almost surely}.
\]
This proves the asserted spatial H\"older regularity,
uniformly in $t\in[0,T]$.\end{proof}

\begin{proof}[Proof of Theorem~\ref{Thm-flow}]
Fix $T>0$. For each integer $R\ge2$, let $\Phi^R$ be the
flow supplied by Theorem~\ref{Thm-flow-moment} for $L^R$.
Lemma~\ref{Lem-stopped-comparison} gives
\[
\Phi_t^{R'}(x)=\Phi_t^R(x),
\qquad t<\tau_R,\quad x\in\Ttwo,\quad R'\ge R\ge2.
\]
We take a common event of probability one for these
identities and the flow properties of all integer cutoffs.

Define $\Phi$ by \eqref{Eq-adapted-pasting}, with $X^R$
replaced by $\Phi^R$. As in the proof of
Proposition~\ref{Prop-linear-general}, this construction
gives a jointly measurable, adapted flow. The identity
\eqref{Eq-pathwise-cutoff-identity}, with $\Phi$ in place
of $X$, gives its c\`adl\`ag trajectories, spatial
continuity and measure preservation.

By consistency,
\[
\Phi_s(x)=\Phi_s^R(x),
\qquad s<\tau_R,\quad x\in\Ttwo.
\]
Hence \eqref{Eq-u-psi} implies
\[
u_s^\Phi=u_s^{\Phi^R},\qquad s<\tau_R.
\]
The drift and noise terms therefore agree with those
of the truncated equation on $[0,\tau_R)$.
Consequently, $\Phi$ satisfies \eqref{Eq-Flow} on each
of these intervals, and hence on $[0,T]$ by
\eqref{Eq-cutoff-exhaustion}.
Lemma~\ref{Lem-stopped-comparison}, applied to any two
solutions driven by $L$, gives uniqueness.

Moreover, $\Phi^R=\Phi$ on $[0,T]\times\Ttwo$ whenever
$\tau_R>T$. Thus
\begin{align}\label{Eq-truncation-probability}
\P\bigl\{\Phi^R\not\equiv\Phi
\text{ on }[0,T]\times\Ttwo\bigr\}
&\le \P(\tau_R\le T)
=1-e^{-T\nu(|z|>R)}
\le T\nu(|z|>R).
\end{align}

To obtain a deterministic H\"older exponent, we now
regard $u^\Phi$ as a prescribed velocity field.
Measure preservation and the kernel estimates give
\begin{align*}
\|u_s^\Phi\|_{L^\infty}
&\le L_{0,K}\|\xi_0\|_{L^\infty},\\
|u_s^\Phi(x)-u_s^\Phi(y)|
&\le L_K\|\xi_0\|_{L^\infty}\gamma(|x-y|).
\end{align*}
The field $u^\Phi$ is progressively measurable and
divergence-free, so it satisfies
Assumption~\ref{Assumption 080101} with a deterministic
constant $L_u>0$.
Proposition~\ref{Prop-linear-general} therefore applies
to the linear equation with drift $u^\Phi$.
Since $\Phi$ already solves this equation, linear
uniqueness identifies it with the flow supplied by that
proposition. Consequently, for every
$0<\alpha_T<e^{-2L_uT}$,
\[
\sup_{t\le T}|\Phi_t(x)-\Phi_t(y)|
\le C_T(\omega)|x-y|^{\alpha_T},
\qquad x,y\in\Ttwo,
\]
where $C_T<\infty$ almost surely.
\end{proof}

\section{The vorticity equation}

We now prove Theorem \ref{Thm-main-intro}. We first show that the flow constructed in Section 3 transports the initial vorticity into a weak solution of \eqref{Eq-Euler}.

\begin{prop}\label{Prop-weak}
Let $\Phi$ be the measure-preserving flow given by Theorem \ref{Thm-flow} and, for $t\in[0,T]$, let $\xi_t$ be defined by \eqref{Eq-xi-flow}. Then $\xi$ admits a density, still denoted by $\xi$, belonging to $L^\infty([0,T]\times\Ttwo\times\Omega)$, which is a weak $L^\infty$ solution of the stochastic Euler equation \eqref{Eq-Euler}.
\end{prop}

\begin{proof}
By measure preservation, for every continuous $\varphi$,
\[
\left|\int_{\Ttwo}\xi_0(x)\varphi(\Phi_t(x))\dx\right|
\le\|\xi_0\|_{L^\infty}\int_{\Ttwo}|\varphi(\Phi_t(x))|\dx
=\|\xi_0\|_{L^\infty}\|\varphi\|_{L^1}.
\]
Thus \eqref{Eq-xi-flow} defines a density $\xi_t$ satisfying $\|\xi_t\|_{L^\infty}\le\|\xi_0\|_{L^\infty}$. For smooth $\varphi$, the same representation and dominated convergence show that $\langle\xi_t,\varphi\rangle$ is adapted and c\`adl\`ag. Approximation in $L^1$, together with the uniform bound on $\xi_t$, gives this conclusion for every $L^1$ test function. In particular, $\xi$ is weakly progressively measurable.

The velocity induced by this vorticity is the drift of $\Phi$. Indeed,
\[
u_s^\Phi(y)
=\int_{\Ttwo}K(y-\Phi_s(x))\xi_0(x)\dx
=\int_{\Ttwo}K(y-x)\xi_s(x)\dx
=u_s^\xi(y).
\]
For $\varphi\in C^\infty(\Ttwo)$, It\^o's formula applied along the flow gives
\begin{align}\label{Eq-test-flow}
\varphi(\Phi_t(x))
=&\varphi(x)+\int_0^t u^\Phi_s(\Phi_s(x))\cdot\nabla\varphi(\Phi_s(x))\ds\nonumber\\
&+\int_0^t\int_B\bigl[\varphi(\varphi_z(\Phi_{s-}(x)))-\varphi(\Phi_{s-}(x))\bigr]\widetilde N(\ds,\dz)\nonumber\\
&+\int_0^t\int_{B^c}\bigl[\varphi(\varphi_z(\Phi_{s-}(x)))-\varphi(\Phi_{s-}(x))\bigr]N(\ds,\dz)\nonumber\\
&+\int_0^t\int_B\left[\varphi(\varphi_z(\Phi_s(x)))-\varphi(\Phi_s(x))
-\sum_{i=1}^dz_i\sigma_i(\Phi_s(x))\cdot\nabla\varphi(\Phi_s(x))\right]\nu(\dz)\ds .
\end{align}
We multiply by $\xi_0(x)$ and integrate over $\Ttwo$. By Lemma \ref{Lem-jump-map}, the small-jump increment is bounded by $C_\varphi|z|$, and the remainder in the last line is bounded by $C_\varphi|z|^2$. These bounds justify the interchange of the spatial integral with the compensated Poisson integral and its drift correction; see \cite{Applebaum2009}. The large-jump integral is a finite sum. Using $u^\Phi=u^\xi$ and \eqref{Eq-xi-flow}, we obtain precisely \eqref{Eq-Ito-weak}.
\end{proof}

For uniqueness, we shall prove the converse: every bounded weak solution is transported by the linear flow associated with its velocity. If $\xi$ were smooth and $\Psi$ denoted this flow, the Marcus chain rule would give
\[
\mathrm d\bigl[\xi_t(\Psi_t(x))\bigr]=0,
\qquad\text{and hence}\qquad
\xi_t(\Psi_t(x))=\xi_0(x).
\]
At the regularity considered here, this calculation must first be performed on a spatial mollification of $\xi$. Following \cite[Section 5]{BFM-16}, we control the error by commutator estimates. We recall the estimate for the drift before treating the additional terms produced by the jumps.

With the periodic mollifier introduced in \eqref{Eq-periodic-mollification}, define
\begin{align}\label{Eq-comm-def}
[v\cdot\nabla,\rho_\varepsilon*]w
:=v\cdot\nabla(\rho_\varepsilon*w)-\rho_\varepsilon*(v\cdot\nabla w).
\end{align}
When $v$ is divergence-free, $v\cdot\nabla w=\operatorname{div}(vw)$ in the sense of distributions. Integration by parts therefore gives
\begin{align}\label{Eq-comm-kernel}
[v\cdot\nabla,\rho_\varepsilon*]w(x)
=\int_{\mathbb R^2}(v(x)-v(x-z))\cdot\nabla\rho_\varepsilon(z)w(x-z)\dz .
\end{align}
The following is the classical commutator estimate; we include the argument in the form used in \cite[Lemma 5.2]{BFM-16}.

\begin{lem}\label{Lem-DL-commutator}
Let $1\le q<\infty$, let $v\in W^{1,q}(\Ttwo;\mathbb R^2)$ be divergence-free, and let $w\in L^\infty(\Ttwo)$. Then
\begin{align}\label{Eq-comm-limit}
\lim_{\varepsilon\downarrow0}
\|[v\cdot\nabla,\rho_\varepsilon*]w\|_{L^q(\Ttwo)}=0,
\end{align}
and we have the bound
\begin{align}\label{Eq-comm-bound}
\|[v\cdot\nabla,\rho_\varepsilon*]w\|_{L^q(\Ttwo)}
\le C\|Dv\|_{L^q(\Ttwo)}\|w\|_{L^\infty(\Ttwo)},
\end{align}
where $C$ depends only on the mollifier.
\end{lem}

At a Marcus jump, the changes $w\mapsto w\circ\varphi_z^{-1}$ and $x\mapsto\varphi_z(x)$ cancel in the composition. After spatial mollification, the error in this cancellation is
\begin{align}\label{Eq-JumpComm}
\mathcal J_{\varepsilon,z}w(x)
:=\bigl[\rho_\varepsilon*(w\circ\varphi_z^{-1})\bigr](\varphi_z(x))
-\rho_\varepsilon*w(x).
\end{align}
Since $\varphi_z$ preserves measure, a change of variables gives
\begin{align}\label{Eq-Jump-mp-form}
\mathcal J_{\varepsilon,z}w(x)
=\int_{\mathbb R^2}\bigl[\rho_\varepsilon(\varphi_z(x)-\varphi_z(y))
-\rho_\varepsilon(x-y)\bigr]w(y)\,\mathrm dy.
\end{align}
Recall that $V_z=\sum_{i=1}^d z_i\sigma_i$, $H_z=\varphi_z-\mathrm{id}$ and $R_z=H_z-V_z$. Thus
\begin{align}\label{Eq-Delta-split}
H_z(x)-H_z(y)=V_z(x)-V_z(y)+R_z(x)-R_z(y).
\end{align}
To integrate the drift correction against $\nu$, we need the quadratic remainder in $z$, since only the second moment of the small jumps is assumed finite. We therefore separate the linear part of the kernel:
\begin{align}\label{Eq-Jump-taylor}
&\rho_\varepsilon(\varphi_z(x)-\varphi_z(y))-\rho_\varepsilon(x-y)\nonumber\\
&\qquad=\nabla\rho_\varepsilon(x-y)\cdot\bigl(V_z(x)-V_z(y)\bigr)
+\mathcal R_{\varepsilon,z}(x,y).
\end{align}
By \eqref{Eq-comm-kernel}, the first term gives precisely the transport commutator:
\begin{align}\label{Eq-first-order-comm}
\int_{\mathbb R^2}\nabla\rho_\varepsilon(x-y)\cdot
\bigl(V_z(x)-V_z(y)\bigr)w(y)\,\mathrm dy
=\sum_{i=1}^d z_i[\sigma_i\cdot\nabla,\rho_\varepsilon*]w(x).
\end{align}
For $z\in B$, we therefore set
\begin{align}\label{Eq-JumpCommComp}
\mathcal K_{\varepsilon,z}w(x)
&:=\mathcal J_{\varepsilon,z}w(x)
-\sum_{i=1}^d z_i[\sigma_i\cdot\nabla,\rho_\varepsilon*]w(x)\nonumber\\
&=\int_{\mathbb R^2}\mathcal R_{\varepsilon,z}(x,y)w(y)\,\mathrm dy.
\end{align}
The following lemma provides the estimates needed for the compensated jump integral and its drift correction.

\begin{lem}\label{Lem-jump-commutator}
Let $w\in L^\infty(\Ttwo)$. Then
\begin{align}\label{Eq-JumpComm-small}
\lim_{\varepsilon\downarrow0}\int_B
\|\mathcal J_{\varepsilon,z}w\|_{L^2(\Ttwo)}^2\nu(\mathrm dz)&=0,
\qquad
\lim_{\varepsilon\downarrow0}\int_B
\|\mathcal K_{\varepsilon,z}w\|_{L^1(\Ttwo)}\nu(\mathrm dz)=0,
\end{align}
and
\begin{align}\label{Eq-JumpComm-large}
\lim_{\varepsilon\downarrow0}\int_{B^c}
\|\mathcal J_{\varepsilon,z}w\|_{L^1(\Ttwo)}\nu(\mathrm dz)=0.
\end{align}
\end{lem}

\begin{proof}
To estimate $\mathcal K_{\varepsilon,z}$,
we expand the kernel along the flow $\varphi_z^r$.
Recall the definition of $\varphi_z^r$ in \eqref{eq transport 02}, we have
\[
\left.\frac{\mathrm d}{\mathrm dr}
\rho_\varepsilon\bigl(\varphi_z^r(x)-\varphi_z^r(y)\bigr)
\right|_{r=0}
=
\nabla\rho_\varepsilon(x-y)\cdot
\bigl(V_z(x)-V_z(y)\bigr).
\]
By Taylor's formula, we obtain that
\begin{align}\label{Eq-R-integral}
\mathcal R_{\varepsilon,z}(x,y)
=
\int_0^1(1-r)\frac{\mathrm d^2}{\mathrm dr^2}
\rho_\varepsilon\bigl(\varphi_z^r(x)-\varphi_z^r(y)\bigr)
\,\mathrm dr,
\end{align}
from which we obtain that
\begin{align*}
|\mathcal R_{\varepsilon,z}(x,y)|
&\le
\int_0^1(1-r)
\left|
\frac{\mathrm d^2}{\mathrm dr^2}
\rho_\varepsilon\bigl(\varphi_z^r(x)-\varphi_z^r(y)\bigr)
\right|\,\mathrm dr\\
&\le
\int_0^1(1-r)\Bigl[
\bigl\|D^2\rho_\varepsilon
\bigl(\varphi_z^r(x)-\varphi_z^r(y)\bigr)\bigr\|
\bigl|V_z(\varphi_z^r(x))-V_z(\varphi_z^r(y))\bigr|^2\\
&\qquad\qquad
+\bigl|\nabla\rho_\varepsilon
\bigl(\varphi_z^r(x)-\varphi_z^r(y)\bigr)\bigr|
\bigl|(DV_z\,V_z)(\varphi_z^r(x))
      -(DV_z\,V_z)(\varphi_z^r(y))\bigr|
\Bigr]\,\mathrm dr\\
&\le
C_\sigma|z|^2\int_0^1(1-r)\Bigl[
|\varphi_z^r(x)-\varphi_z^r(y)|^2
\bigl\|D^2\rho_\varepsilon
\bigl(\varphi_z^r(x)-\varphi_z^r(y)\bigr)\bigr\|\\
&\qquad\qquad
+|\varphi_z^r(x)-\varphi_z^r(y)|
\bigl|\nabla\rho_\varepsilon
\bigl(\varphi_z^r(x)-\varphi_z^r(y)\bigr)\bigr|
\Bigr]\,\mathrm dr,
\end{align*}
where the last step is due to the fact that
$\|DV_z\|_{L^\infty}\le L_\sigma|z|$ and
\[
\operatorname{Lip}(DV_z\,V_z)
\le
\operatorname{Lip}(DV_z)\|V_z\|_{L^\infty}
+\|DV_z\|_{L^\infty}^2
\le C_\sigma|z|^2.
\]
Integrating in $y$ and using Fubini's theorem, we obtain
\begin{align*}
\int_{\mathbb R^2}
|\mathcal R_{\varepsilon,z}(x,y)|\,\mathrm dy
&\le C_\sigma|z|^2
\int_0^1(1-r)\int_{\mathbb R^2}
\Bigl[
|\varphi_z^r(x)-\varphi_z^r(y)|^2
\bigl\|D^2\rho_\varepsilon
\bigl(\varphi_z^r(x)-\varphi_z^r(y)\bigr)\bigr\|\\
&\qquad\qquad\qquad
+|\varphi_z^r(x)-\varphi_z^r(y)|
\bigl|\nabla\rho_\varepsilon
\bigl(\varphi_z^r(x)-\varphi_z^r(y)\bigr)\bigr|
\Bigr]\,\mathrm dy\,\mathrm dr.
\end{align*}
For each fixed $r$, the map $\varphi_z^r$ preserves Lebesgue
measure. The change of variables
$v=\varphi_z^r(x)-\varphi_z^r(y)$ therefore gives
\begin{align*}
\int_{\mathbb R^2}
|\mathcal R_{\varepsilon,z}(x,y)|\,\mathrm dy
&\le C_\sigma|z|^2
\int_0^1(1-r)\,\mathrm dr
\int_{\mathbb R^2}
\left(
|v|^2\|D^2\rho_\varepsilon(v)\|
+|v|\,|\nabla\rho_\varepsilon(v)|
\right)\,\mathrm dv\\
&=\frac{C_\sigma|z|^2}{2}
\int_{\mathbb R^2}
\left(
|v|^2\|D^2\rho(v)\|
+|v|\,|\nabla\rho(v)|
\right)\,\mathrm dv\le C|z|^2,
\end{align*}
uniformly in $x$ and $\varepsilon$, where the equality follows
from the scaling of the mollifier.
It follows from \eqref{Eq-JumpCommComp} that
\begin{align}\label{Eq-K-dom}
\|\mathcal K_{\varepsilon,z}w\|_{L^1}
\le
\|\mathcal K_{\varepsilon,z}w\|_{L^2}
\le
\|\mathcal K_{\varepsilon,z}w\|_{L^\infty}
\le C|z|^2\|w\|_{L^\infty}.
\end{align}

To estimate $\mathcal J_{\varepsilon,z}$, we return to
\eqref{Eq-JumpCommComp} and apply
Lemma~\ref{Lem-DL-commutator} with $q=2$. This gives
\begin{align*}
\|\mathcal J_{\varepsilon,z}w\|_{L^2}
&\le
\|\mathcal K_{\varepsilon,z}w\|_{L^2}
+\sum_{i=1}^d|z_i|
\|[\sigma_i\cdot\nabla,\rho_\varepsilon*]w\|_{L^2}\\
&\le
C|z|^2\|w\|_{L^\infty}
+C\sum_{i=1}^d|z_i|\|D\sigma_i\|_{L^2}
\|w\|_{L^\infty}\\
&\le C(|z|^2+|z|)\|w\|_{L^\infty}.
\end{align*}
Since $|z|\le1$, we have proved
\begin{align}\label{Eq-JK-dom}
\|\mathcal J_{\varepsilon,z}w\|_{L^2}
\le C|z|\|w\|_{L^\infty},
\qquad
\|\mathcal K_{\varepsilon,z}w\|_{L^1}
\le C|z|^2\|w\|_{L^\infty},
\qquad z\in B,
\end{align}
where $C$ depends only on the noise fields and the mollifier.
For each fixed $z$, approximation by convolution gives
\[
\lim_{\varepsilon\downarrow0}
\left(
\|\rho_\varepsilon*(w\circ\varphi_z^{-1})-w\circ\varphi_z^{-1}\|_{L^2}
+\|\rho_\varepsilon*w-w\|_{L^2}
\right)=0.
\]
Using measure preservation in the first term, we conclude that
\[
\lim_{\varepsilon\downarrow0}\|\mathcal J_{\varepsilon,z}w\|_{L^2}=0,
\qquad z\in\mathbb R^d.
\]
Lemma \ref{Lem-DL-commutator} and \eqref{Eq-JumpCommComp} further give
\[
\lim_{\varepsilon\downarrow0}\|\mathcal K_{\varepsilon,z}w\|_{L^1}=0,
\qquad z\in B.
\]
The bounds in \eqref{Eq-JK-dom} are integrable in the required powers because $\int_B|z|^2\nu(\mathrm dz)<\infty$. Dominated convergence proves both limits in \eqref{Eq-JumpComm-small}. For the large jumps, we use instead
\begin{align}\label{Eq-K-dom}
\|\mathcal J_{\varepsilon,z}w\|_{L^1}
\le2\|w\|_{L^1},\qquad z\in B^c.
\end{align}
Since $\nu(B^c)<\infty$, dominated convergence gives \eqref{Eq-JumpComm-large} as well.
\end{proof}

We return to the characteristic calculation above. The preceding estimates allow us to remove the spatial mollification and recover the transport identity, as in \cite[Proposition 5.3]{BFM-16}.
\begin{prop}\label{Prop-identification}
Let $\xi\in L^\infty([0,T]\times\Ttwo\times\Omega)$ be a weak solution of \eqref{Eq-Ito-weak} with initial condition $\xi_0$. Let
$$
u_t=K*\xi_t
$$
and let $\Psi$ be the measure-preserving c\`adl\`ag Marcus flow solving the linear equation \eqref{Eq-linear} with this drift, supplied by Proposition \ref{Prop-linear-general}. Then, outside one null set, for every $t\in[0,T]$ and every $\varphi\in C^\infty(\Ttwo)$,
\begin{align}\label{Eq-identification}
\langle \xi_t,\varphi\rangle
=\int_{\Ttwo}\xi_0(x)\varphi(\Psi_t(x))\dx .
\end{align}
\end{prop}

\begin{proof}
We shall prove that $\xi_t\circ\Psi_t=\xi_0$ for almost every $(x,\omega)$ at each fixed time $t$. Measure preservation will then give \eqref{Eq-identification}. Since $\xi$ is only bounded, we first consider $\xi^\varepsilon=\rho_\varepsilon*\xi$. Testing \eqref{Eq-Ito-weak} against $\rho_\varepsilon(x-\cdot)$, we obtain
\begin{align}\label{Eq-mollified-Ito}
\d\xi_t^\varepsilon(x)+u_t(x)\cdot\nabla\xi_t^\varepsilon(x)\dt
={}&[u_t\cdot\nabla,\rho_\varepsilon*]\xi_t(x)\dt\nonumber\\
&+\int_B\bigl[\rho_\varepsilon*(\xi_{t-}\circ\varphi_z^{-1})(x)-\xi_{t-}^\varepsilon(x)\bigr]\widetilde N(\dt,\dz)\nonumber\\
&+\int_B\biggl[\rho_\varepsilon*(\xi_t\circ\varphi_z^{-1})(x)-\xi_t^\varepsilon(x)
+\sum_{i=1}^dz_i\sigma_i(x)\cdot\nabla\xi_t^\varepsilon(x)\nonumber\\
&\hspace{7em}-\sum_{i=1}^dz_i[\sigma_i\cdot\nabla,\rho_\varepsilon*]\xi_t(x)\biggr]\nu(\dz)\dt\nonumber\\
&+\int_{B^c}\bigl[\rho_\varepsilon*(\xi_{t-}\circ\varphi_z^{-1})(x)-\xi_{t-}^\varepsilon(x)\bigr]N(\dt,\dz).
\end{align}
Apply It\^o's formula $\xi_t^\varepsilon(\Psi_t(x))$, we have
\begin{align}\label{Eq-Ito-Wentzell-error}
\xi_t^\varepsilon(\Psi_t(x))-\xi_0^\varepsilon(x)
=&\int_0^t [u_s\cdot\nabla,\rho_\varepsilon*]\xi_s(\Psi_s(x))\ds
+\int_0^t\int_B
\mathcal J_{\varepsilon,z}\xi_{s-}(\Psi_{s-}(x))\,\widetilde N(\ds,\dz)\nonumber\\
&+\int_0^t\int_{B^c}
\mathcal J_{\varepsilon,z}\xi_{s-}(\Psi_{s-}(x))\,N(\ds,\dz)
+\int_0^t\int_B
\mathcal K_{\varepsilon,z}\xi_s(\Psi_s(x))\,\nu(\dz)\ds.
\end{align}
Since $\Psi$ preserves measure, integrating in space and taking expectationsas we obtain 
\begin{align}\label{Eq-Ieps-red}
&\E\|\xi_t^\varepsilon\circ\Psi_t-\xi_0^\varepsilon\|_{L^1(\Ttwo)}\nonumber\\
&\quad\le
\E\int_0^t\|[u_s\cdot\nabla,\rho_\varepsilon*]\xi_s\|_{L^1(\Ttwo)}\ds
+\left(\E\int_0^t\int_B
\|\mathcal J_{\varepsilon,z}\xi_{s-}\|_{L^2(\Ttwo)}^2\nu(\dz)\ds\right)^{1/2}\nonumber\\
&\qquad\quad+
\E\int_0^t\int_{B^c}
\|\mathcal J_{\varepsilon,z}\xi_{s-}\|_{L^1(\Ttwo)}\nu(\dz)\ds
+\E\int_0^t\int_B
\|\mathcal K_{\varepsilon,z}\xi_s\|_{L^1(\Ttwo)}\nu(\dz)\ds.
\end{align}
For almost every $(s,\omega)$,
Lemma~\ref{Lem-DL-commutator} gives
\[
\lim_{\varepsilon\downarrow0}
\|[u_s\cdot\nabla,\rho_\varepsilon*]\xi_s\|_{L^1(\Ttwo)}=0.
\]
Besides, we have
\begin{align}\label{Eq-Ieps-dom}
\|[u_s\cdot\nabla,\rho_\varepsilon*]\xi_s\|_{L^1}
&\le C\|Du_s\|_{L^1}\|\xi_s\|_{L^\infty}
\le C\|\xi\|_{L^\infty([0,T]\times\Ttwo\times\Omega)}^2.
\end{align}
By dominated convergence theorem, we obtain
\[
\lim_{\varepsilon\downarrow0}
\E\int_0^t
\|[u_s\cdot\nabla,\rho_\varepsilon*]\xi_s\|_{L^1(\Ttwo)}
\,\mathrm ds=0.
\]

Using \eqref{Eq-JK-dom} and \eqref{Eq-K-dom}, we have
\begin{align*}
\int_B\|\mathcal J_{\varepsilon,z}\xi_{s-}\|_{L^2}^2\nu(\dz)
&\le C\|\xi\|_{L^\infty}^2\int_B|z|^2\nu(\dz),\\
\int_B\|\mathcal K_{\varepsilon,z}\xi_s\|_{L^1}\nu(\dz)
&\le C\|\xi\|_{L^\infty}\int_B|z|^2\nu(\dz),\\
\int_{B^c}\|\mathcal J_{\varepsilon,z}\xi_{s-}\|_{L^1}\nu(\dz)
&\le 2\|\xi\|_{L^\infty}\nu(B^c).
\end{align*}
Comibined dominated convergence theorem with Lemma \ref{Lem-jump-commutator}, we have
\begin{align}
\lim_{\varepsilon\downarrow0}
\E\int_0^t\int_B
\|\mathcal J_{\varepsilon,z}\xi_{s-}\|_{L^2}^2\nu(\dz)\ds&=0,\label{Eq-IIeps-red}\\
\lim_{\varepsilon\downarrow0}
\E\int_0^t\int_{B^c}
\|\mathcal J_{\varepsilon,z}\xi_{s-}\|_{L^1}\nu(\dz)\ds&=0,\label{Eq-IIIeps-red}\\
\lim_{\varepsilon\downarrow0}
\E\int_0^t\int_B
\|\mathcal K_{\varepsilon,z}\xi_s\|_{L^1}\nu(\dz)\ds&=0.\label{Eq-IVeps-red}
\end{align}
It follows from \eqref{Eq-Ieps-red} that
\begin{align}\label{Eq-pullback-convergence}
\lim_{\varepsilon\downarrow0}
\E\|\xi_t^\varepsilon\circ\Psi_t-\xi_0^\varepsilon\|_{L^1(\Ttwo)}=0.
\end{align}
On the other hand, spatial mollification and measure preservation give $\lim_{\varepsilon\downarrow0}
\|\xi_0^\varepsilon-\xi_0\|_{L^1}=0$ and
\begin{align*}
\lim_{\varepsilon\downarrow0}
\E\|\xi_t^\varepsilon\circ\Psi_t-\xi_t\circ\Psi_t\|_{L^1}
&=\lim_{\varepsilon\downarrow0}
\E\|\xi_t^\varepsilon-\xi_t\|_{L^1}=0.
\end{align*}
Thus $\xi_t(\Psi_t(x))=\xi_0(x)$ for almost every $(x,\omega)$ at each fixed $t$. For every smooth test function $\varphi$, measure preservation now yields
\[
\langle\xi_t,\varphi\rangle
=\int_{\Ttwo}\xi_t(\Psi_t(x))\varphi(\Psi_t(x))\dx
=\int_{\Ttwo}\xi_0(x)\varphi(\Psi_t(x))\dx.
\]

To obtain the identity simultaneously for all times and tests, choose a countable dense set of times containing $T$ and a countable uniformly dense family of smooth test functions. Outside one null set, the identity holds for all these choices. Both sides are c\`adl\`ag in time, by the weak formulation and dominated convergence, respectively. Right continuity extends the identity to every $t<T$, while $T$ was included from the outset. Density of the test family and the uniform bound on $\xi$ then give \eqref{Eq-identification}.
\end{proof}

The transport identity shows that the characteristic flow of any bounded weak solution solves \eqref{Eq-Flow}. Uniqueness in Theorem \ref{Thm-flow} therefore gives uniqueness of the vorticity.

\begin{thm}\label{Thm-vorticity-unique}
Under Assumption \ref{Ass-main} and \eqref{Ass-Levy}, the weak $L^\infty$ solution of the stochastic Euler vorticity equation \eqref{Eq-Ito-weak} is unique.
\end{thm}

\begin{proof}
Let $\xi$ be a bounded weak solution, and let $\Psi$ solve the linear equation with drift $u=K*\xi$. By Proposition \ref{Prop-identification},
$$
\langle \xi_t,\varphi\rangle
=\int_{\Ttwo}\xi_0(x)\varphi(\Psi_t(x))\dx .
$$
The velocity can therefore be written, for almost every $x$,
\begin{align}
u_t(x)=K*\xi_t(x)
=\int_{\Ttwo}K(x-\Psi_t(y))\xi_0(y)\dy .
\end{align}
Both sides have log-Lipschitz representatives, so this identity holds everywhere. Thus $u=u^\Psi$ and $\Psi$ solves the nonlinear equation \eqref{Eq-Flow}. Its uniqueness, given by Theorem \ref{Thm-flow}, determines $\Psi$ and hence $\xi$.
Together with Proposition \ref{Prop-weak}, this proves Theorem \ref{Thm-main-intro}.
\end{proof}


\begin{thebibliography}{99}

\bibitem{Applebaum2009}
D. Applebaum, \emph{L\'evy Processes and Stochastic Calculus}, 2nd ed., Cambridge Studies in Advanced Mathematics 116, Cambridge University Press, 2009.

\bibitem{BessaihFlandoli1999}
H. Bessaih and F. Flandoli, 2-D Euler equation perturbed by noise, \emph{NoDEA Nonlinear Differential Equations Appl.} \textbf{6} (1999), 35--54.

\bibitem{BFM-16}
Z. Brze\'zniak, F. Flandoli and M. Maurelli, Existence and uniqueness for stochastic 2D Euler flows with bounded vorticity, \emph{Arch. Ration. Mech. Anal.} \textbf{221} (2016), 107--142.

\bibitem{BrzezniakPeszat2001}
Z. Brze\'zniak and S. Peszat, Stochastic two dimensional Euler equations, \emph{Ann. Probab.} \textbf{29} (2001), 1796--1832.

\bibitem{BPZZ25}
Z. Brze\'zniak, E. Priola, J. Zhai and J. Zhu,
Stochastic transport equation with L\'evy noise,
preprint,
\href{https://arxiv.org/abs/2512.17727}{arXiv:2512.17727},
2025.

\bibitem{ChevyrevFriz2019}
I. Chevyrev and P. K. Friz, Canonical RDEs and general semimartingales as rough paths, \emph{Ann. Probab.} \textbf{47} (2019), 420--463.

\bibitem{CrippaStefani2024}
G. Crippa and G. Stefani, An elementary proof of existence and uniqueness for the Euler flow in localized Yudovich spaces, \emph{Calc. Var. Partial Differential Equations} \textbf{63} (2024), no. 7, Paper No. 168, 31 pp.

\bibitem{DiPernaLions1989}
R. J. DiPerna and P.-L. Lions, Ordinary differential equations, transport theory and Sobolev spaces, \emph{Invent. Math.} \textbf{98} (1989), 511--547.

\bibitem{FlandoliGaleatiLuo2021}
F. Flandoli, L. Galeati and D. Luo, Scaling limit of stochastic 2D Euler equations with transport noises to the deterministic Navier--Stokes equations, \emph{J. Evol. Equ.} \textbf{21} (2021), 567--600.

\bibitem{FlandoliPapiniRehmeier2025}
F. Flandoli, A. Papini and M. Rehmeier, Average dissipation for stochastic transport equations with L\'evy noise, in \emph{Stochastic Transport in Upper Ocean Dynamics III}, Mathematics of Planet Earth 13, Springer, Cham, 2025, pp.\ 45--59.

\bibitem{Galeati2020}
L. Galeati, On the convergence of stochastic transport equations to a deterministic parabolic one, \emph{Stoch. Partial Differ. Equ. Anal. Comput.} \textbf{8} (2020), 833--868.

\bibitem{GaleatiLeahyNilssen2026}
L. Galeati, J.-M. Leahy and T. Nilssen, On the well-posedness of (nonlinear) rough continuity equations, \emph{J. Differential Equations} \textbf{462} (2026), 114124.

\bibitem{HartmannPavlyukevich2023}
L.-S. Hartmann and I. Pavlyukevich, First-order linear Marcus SPDEs, \emph{Stochastics and Dynamics} \textbf{23} (2023), 2350054.

\bibitem{Kim2002}
J. U. Kim, On the stochastic Euler equations in a two-dimensional domain, \emph{SIAM J. Math. Anal.} \textbf{33} (2002), 1211--1227.

\bibitem{KPP95}
T. G. Kurtz, E. Pardoux and P. Protter, Stratonovich stochastic differential equations driven by general semimartingales, \emph{Ann. Inst. H. Poincar\'e Probab. Statist.} \textbf{31} (1995), 351--377.

\bibitem{Kunita2019}
H. Kunita, \emph{Stochastic Flows and Jump-Diffusions}, Probability Theory and Stochastic Modelling 92, Springer, Singapore, 2019.

\bibitem{LuoTeng2025}
D. Luo and F. Teng, Eddy viscosity by L\'evy transport noises, preprint, \href{https://arxiv.org/abs/2510.13463v2}{arXiv:2510.13463v2}, 2026.

\bibitem{MajdaBertozzi2002}
A. J. Majda and A. L. Bertozzi, \emph{Vorticity and Incompressible Flow}, Cambridge Texts in Applied Mathematics, Cambridge University Press, 2002.

\bibitem{MarchioroPulvirenti1994}
C. Marchioro and M. Pulvirenti, \emph{Mathematical Theory of Incompressible Nonviscous Fluids}, Applied Mathematical Sciences 96, Springer, New York, 1994.

\bibitem{RoveriTriggiano2026}
L. Roveri and F. Triggiano, Well-posedness of rough 2D Euler equations with bounded vorticity, \emph{SIAM J. Math. Anal.} \textbf{58} (2026), 3178--3209.



\bibitem{Yudovich1963}
V. I. Yudovich, Non-stationary flows of an ideal incompressible fluid, \emph{U.S.S.R. Comput. Math. Math. Phys.} \textbf{3} (1963), 1407--1456.

\bibitem{Yudovich1995}
V. I. Yudovich, Uniqueness theorem for the basic nonstationary problem in the dynamics of an ideal incompressible fluid, \emph{Math. Res. Lett.} \textbf{2} (1995), no. 1, 27--38.

\end{thebibliography}
\end{document}